\documentclass[review,4p,times,singlecolumn]{elsarticle}
\AtBeginDocument{

  \setcounter{topnumber}{3}
  \setcounter{totalnumber}{4}
}
\usepackage{float}
\usepackage{placeins}
\usepackage{array}    
\usepackage{booktabs}
\usepackage[margin=1in]{geometry}
\usepackage{amsmath,amssymb,amsthm}
\usepackage{graphicx,booktabs}
\usepackage{orcidlink}
\usepackage{mathtools}
\hypersetup{hidelinks}
\numberwithin{equation}{section}

\theoremstyle{plain}
\newtheorem{theorem}{Theorem}
\newtheorem{proposition}{Proposition}
\newtheorem{lemma}{Lemma}
\newtheorem{corollary}{Corollary}
\newtheorem{definition}{Definition}
\newtheoremstyle{remstyle}{\topsep}{\topsep}{}{}{\bfseries}{.}{.5em}{}
\theoremstyle{remstyle}
\newtheorem{remark}{Remark}
\newtheorem{condition}{Condition}

\DeclareMathOperator{\Rea}{Re}
\DeclareMathOperator{\Ima}{Im}
\DeclareMathOperator{\dist}{dist}
\DeclareMathOperator{\spn}{span}
\newcommand{\dd}{\mathrm{d}}
\newcommand{\Lap}{\triangle_k}
\newcommand{\Hk}{\mathcal H_k}
\newcommand{\ip}[2]{\langle #1,#2\rangle_k}
\newcommand{\ipL}[2]{\langle #1,#2\rangle}
\newcommand{\ph}{\hat\Phi}
\newcommand{\cM}{\mathcal M_k}
\newcommand{\cS}{\mathcal S_k}
\newcommand{\cSo}{\mathcal S_{k,0}}
\newcommand{\cA}{\mathcal A_k}
\newcommand{\cB}{\mathcal B_k}
\newcommand{\cX}{\mathcal X_k}
\newcommand{\BF}{B_{\mathrm F}}
\newcommand{\Lapv}[1]{\triangle_{k,#1}}
\newcommand{\tV}{\breve V}
\newcommand{\tphi}{\breve\phi}

\allowdisplaybreaks

\begin{document}
\begin{frontmatter}
\title{Fredholm Backstepping for the Linearized\\ Cahn--Hilliard--Navier--Stokes Channel}
\author[inst1]{Miroslav Krstic, \orcidlink{0000-0002-5523-941X}}\ead{mkrstic@ucsd.edu}
		\author[inst2] {Ionu\c{t} Munteanu\corref{cor1}, \orcidlink{0000-0002-0252-8517}}
		\ead{ionut.munteanu@uaic.ro}
		\cortext[cor1]{Corresponding author}
		\address[inst1]{Department of Mechanical and Aerospace Engineering, University of California, San Diego, La Jolla, CA 92093-0411, USA}
		\address[inst2]{Department of Mathematics, ``Alexandru Ioan Cuza'' University of Ia\c{s}i, and ``Octav Mayer'' Institute of Mathematics of the Romanian Academy, 700506 Ia\c{s}i, Romania}

\begin{abstract}
We consider a coupled parabolic system in a two-dimensional channel: the incompressible Navier--Stokes equations and a fourth-order Cahn--Hilliard equation. The problem is to assign an arbitrary decay rate by boundary feedback, without multiplicity or nonresonance hypotheses on the plant. Linearized about a stratified-Poiseuille equilibrium, the system reduces to coupled fourth-order boundary problems whose two spectral families undergo infinitely many near-coincidences. We place no resctictions on the Reynolds number, immiscibility, mobility, Korteweg coefficient, or stratified equilibrium. We use four wall inputs: the two velocity components, the contact angle, and the phase flux. The feedback is constructed through a Fredholm transformation on nearest-neighbour velocity-phase spectral pairs, with two inputs carrying the Fredholm feedback and a finite-rank Heymann pre-feedback through all four inputs, making the plant controllable from them. The transformation is boundedly invertible by a Fredholm-index argument, and maps the closed loop onto an explicitly shifted Stokes--Cahn--Hilliard target. Numerical simulation is provided.
\\  \end{abstract}

\end{frontmatter}
\newpage
\begingroup\small\tableofcontents\endgroup
\newpage

\section{Introduction}

\subsection{Problem}

Coupling two dissipative PDEs does not necessarily make stabilization easier. In the Cahn--Hilliard--Navier--Stokes system, viscous fluid dynamics is coupled to a fourth-order phase-separation equation, and the coupling is skew in the natural energy. Each subsystem has its own instability mechanism, while the coupled system provides no energy estimate that can enforce a prescribed decay rate. The question of this paper is whether boundary feedback at one wall can nevertheless impose an arbitrary exponential decay rate, with no restriction on the Reynolds number, the immiscibility, or the spectral multiplicities of the linearized plant.

The system is model H of two-phase incompressible flow \cite{HH77}. A phase field $\Phi$ distinguishes the two liquids and varies continuously across a diffuse interface of width $\lambda^{-1/2}$, $\lambda$ the immiscibility; the velocity transports $\Phi$, while the chemical potential generated by $\Phi$ acts back on the momentum equation through the Korteweg force. In a plane channel we linearize about a stratified Poiseuille equilibrium, $\hat\Phi=\hat\Phi(y)$. The resulting operator couples the Orr--Sommerfeld dynamics of the velocity to the fourth-order Cahn--Hilliard dynamics of the phase field through the equilibrium phase gradient $\hat\Phi'$, supported in the interface. The boundary data at the upper wall are four: the two velocity components, and the Neumann and third-order traces of $\Phi$, the contact angle and the phase flux; the feedback is through these four.

Physically, the layer is the diffuse interface of two immiscible liquids, and stratified flow of two liquids in a channel is the configuration of polymer \emph{coextrusion}, \emph{microfluidic} liquid--liquid devices, and oil--water \emph{pipelines}; the contact angle is set by the wall chemistry or by electrowetting, and the phase flux by a wall that exchanges material with the mixture, so the four traces are the controls these processes have.

The paper continues \cite{NSF26}, which stabilizes the single-phase channel at any Reynolds number by Fredholm backstepping with a Heymann pre-feedback, and \cite{Yih26}, which treats the two-fluid channel with the interface modeled as infinitely thin: there the interface is a scalar state coupled to two velocity fields through transmission conditions, the spectrum is simple and uniformly separated, and the scalar design of \cite{NSF26} applies as it stands. Here the phase field is a fourth-order field with a spectrum of its own; the velocity and phase spectra grow like $n^2$ and $m^4$, interlace, and come within a spectral gap of each other infinitely often, so a scalar Fredholm transformation would require restrictions on these near-resonances; the present transformation is $2\times2$, with two Fredholm inputs, the tangential velocity and the contact angle, while the normal velocity and the phase flux carry only the pre-feedback. The present model has matched viscosities, so the interfacial instability of \cite{Yih26} is absent; the instabilities are the Poiseuille and the spinodal ones, and their coupling, which gives energy estimates no rate for the coupled low modes, has to be carried by the transformation.

\subsection{Literature}

The model is model H of Hohenberg and Halperin \cite{HH77}, in the form given by Gurtin, Polignone and Vi\~nals \cite{GPV96}; its analysis in a channel under shear goes back to Boyer \cite{Boyer99}, and the long-time behavior and the instability of the sheared two-phase state are studied by Gal and Grasselli \cite{GG10,GG11}. Boundary control of the single-phase channel at arbitrary Reynolds number was obtained by Volterra backstepping in \cite{VK07}, whose gains grow exponentially with the Reynolds number and have been computed at moderate values of it, and by spectral finite-dimensional feedback in \cite{Barbu2007,Munteanu2011,Munteanu2012}, the latter with actuation of one velocity component, the controllability of finite-dimensional Galerkin approximations of the Navier--Stokes equations from the boundary being \cite{LZ98}; \cite{Raymond2006} treats bounded domains, and \cite{Barbu2013,Munteanu2017} give the finite-dimensional boundary feedback for general parabolic equations, the second without the linear-independence requirement on the wall traces of the unstable eigenfunctions of the first. 

Fredholm backstepping was developed by Coron and coauthors for the Kuramoto--Sivashinsky equation \cite{CoronLu2015} and other equations; the abstract theorem for a single control vector with a Riesz basis of eigenvectors is \cite{HayatLoko26}, and the parabolic case with the equivalence of spectral and approximate controllability is \cite{BoulardHayat2025}. For the Kuramoto--Sivashinsky equation, one boundary input controls the linearization only off a countable set of anti-diffusion values \cite{Cerpa2010}, and a second input at the same end restores controllability \cite{CGM17}; the $k$-th Fourier mode of the linearized Cahn--Hilliard equation at a uniform equilibrium is that plant under no-flux conditions.

Control of the Cahn--Hilliard equation has been by interior actuation: feedback stabilization and optimal control in \cite{YongZheng91}; stabilization of the Cahn--Hilliard phase-field system by finite-dimensional interior feedback in \cite{BCGM17}; stabilization to trajectories by finite-dimensional static output feedback with distributed or pointwise actuators, with a numerical approximation, in \cite{EFKR25}, and for the nonisothermal system in \cite{AFR25}. Boundary actuation of a Cahn--Hilliard system appears in \cite{CGM20}, through the temperature flux of the conserved phase-field model. For the coupled Cahn--Hilliard--Navier--Stokes system, optimal control is treated in \cite{HW14,FRS16} with distributed controls and in \cite{BM26} with boundary control of the velocity, and boundary stabilization of the linearized channel flow of a binary mixture is the subject of \cite{Munteanu21}: tangential velocity actuation on both walls, finitely many unstable modes displaced by a finite-dimensional feedback, at a rate determined by the spectrum, for a linearization in which the immiscibility coefficient is replaced by its mean and the equilibrium phase by its antisymmetric part, under the assumptions that the mean of $3\hat\Phi^2-1$ is nonnegative and the unstable eigenvalues are semisimple. No result assigns a prescribed rate to the coupled system, and none actuates the phase field at the wall.

\subsection{Contribution}

\paragraph*{Rapid stabilization of the diffuse-interface two-phase channel.}
We achieve any prescribed decay rate, at any Reynolds number and immiscibility, by actuating both the velocity and the phase field at one wall. Unlike the sharp-interface problem of \cite{Yih26}, the phase field has its own fourth-order spectrum, which repeatedly approaches the velocity spectrum, and a scalar Fredholm design would require restrictions on these near-resonances. We remove this restriction with a $2\times2$ Fredholm transformation: each phase mode is paired with its nearest velocity mode, and the two stabilizing wall inputs act jointly on the pair. No spectral restriction is imposed on the plant.

\vspace{-1.2ex}
\paragraph*{Two technical innovations make this result possible.}
First, the growth of the wall coefficients identifies the tangential velocity and the contact angle as the two Fredholm inputs, while the normal velocity and the phase flux carry only the finite-rank pre-feedback. Second, because the scalar completeness argument of \cite{NSF26,Yih26} does not extend to two Fredholm inputs, we prove invertibility of the transformation directly, by a Fredholm-index argument, using an explicit coefficient system with a contractive infinite tail and a finite Schur complement.

\section{Linearized Cahn--Hilliard--Navier--Stokes channel and main result}\label{sec:model}

Velocity $(U,V)$, pressure $P$, phase $\Phi$, chemical potential $\mathcal M$; $\gamma$ Korteweg coefficient, $\rho_0$ mobility, $\varepsilon$ interface thickness, $\lambda=1/\varepsilon^2$ immiscibility; $\Omega=(-\infty,\infty)\times[0,1]$:
\begin{subequations}\label{grp:NS}
\begin{eqnarray}
U_t&=&\dfrac1{Re}\Delta U-UU_x-VU_y-P_x+\gamma\mathcal M\Phi_x,\label{eq:NS}\\
V_t&=&\dfrac1{Re}\Delta V-UV_x-VV_y-P_y+\gamma\mathcal M\Phi_y,\qquad U_x+V_y=0,\label{eq:NS2}\\
\Phi_t&=&\rho_0\Delta\mathcal M-U\Phi_x-V\Phi_y,\qquad
\mathcal M=-\varepsilon^2\Delta\Phi+\Phi^3-\Phi .\label{eq:CH}
\end{eqnarray}
\end{subequations}
Equilibrium, stratified, i.e.\ independent of $x$: $U^e=4y(1-y)$, $V^e=0$, $P^e=P_0-\dfrac8{Re}x+\gamma\hat{\mathcal M}\ph(y)$, $P_0$ a reference pressure, with $\ph=\ph(y)$ any solution of $-\varepsilon^2\ph''+\ph^3-\ph=\hat{\mathcal M}$, $\ph'(0)=\ph'(1)=0$, $\hat{\mathcal M}$ constant, the uniform state $\ph\equiv\Phi_0$ included. The equation for $\ph$ does not involve $U^e$: with $V^e=0$ and $\ph$ independent of $x$ the transport term vanishes, so the velocity and the phase equilibria are chosen independently of each other. Fluctuations $u,V,p,\phi,\mu$; $a(y)\coloneqq3\ph(y)^2-1$. Linearized equations:
\begin{subequations}\label{grp:linu}
\begin{eqnarray}
u_t&=&\dfrac1{Re}\Delta u+4y(y-1)u_x+4(2y-1)V-p_x+\gamma\hat{\mathcal M}\phi_x,\label{eq:linu}\\
V_t&=&\dfrac1{Re}\Delta V+4y(y-1)V_x-p_y+\gamma\hat{\mathcal M}\phi_y+\gamma\ph'\mu,\label{eq:linV}\\
\phi_t&=&\rho_0\Delta\mu+4y(y-1)\phi_x-\ph'V,\qquad \mu=-\varepsilon^2\Delta\phi+a\phi,\label{eq:linphi}
\end{eqnarray}
\end{subequations}
with $u_x+V_y=0$, $\Delta p=8(2y-1)V_x+\gamma[\hat{\mathcal M}\Delta\phi+(\ph'\mu)_y]$, and wall conditions
\begin{subequations}\label{grp:bcphys}
\begin{eqnarray}
u(x,0)&=&V(x,0)=0,\qquad u(x,1)=U_c,\qquad V(x,1)=V_c,\label{eq:bcphys}\\
\phi_y(x,0)&=&\phi_{yyy}(x,0)=0,\qquad \phi_y(x,1)=\Theta_c,\qquad \phi_{yyy}(x,1)=J_c .\label{eq:bcphys2}
\end{eqnarray}
\end{subequations}
The channel is taken periodic of period $L$ in $x$, $\Omega_L\coloneqq(\mathbb R/L\mathbb Z)\times(0,1)$, and the initial field $(u,V,\phi)(\cdot,0)$ is given. The main result, in these variables, is the following.

\begin{theorem}[A rapidly stabilizing feedback through the four wall inputs exists]\label{thm:exist}
Let $Re>0$, $L>0$, $\gamma,\rho_0,\lambda>0$, a stratified equilibrium $\ph$, and a decay rate $\omega>0$ be given. There exist real kernels $\mathcal G^{V}_m,\mathcal G^{\phi}_m\in L^2\big((\mathbb R/L\mathbb Z)\times(0,1)\big)$, $m=1,\dots,4$, real gains $g_0,h_2,h_4\in L^2(0,1)$, and a Hilbert space $X$, continuously embedded in $L^2(\Omega_L)^3$ and containing every smooth field $(u,V,\phi)$ with $u_x+V_y=0$, $V(\cdot,0)=0$ and $V(\cdot,1)=V_c$, such that the feedback
\begin{subequations}\label{grp:physfb}
\begin{eqnarray}
\begin{pmatrix}V_c\\J_c\\U_c\\\Theta_c\end{pmatrix}(t,x)
&=&\int_0^L\!\!\int_0^1\begin{pmatrix}\mathcal G^V_1&\mathcal G^\phi_1\\ \mathcal G^V_2&\mathcal G^\phi_2\\ \mathcal G^V_3&\mathcal G^\phi_3\\ \mathcal G^V_4&\mathcal G^\phi_4\end{pmatrix}(x-\xi,\eta)
\begin{pmatrix}V(t,\xi,\eta)\\ \phi(t,\xi,\eta)\end{pmatrix}\dd\eta\dd\xi
+\;\begin{pmatrix}0\\ \Theta_2\\ \Theta_3\\ \Theta_4\end{pmatrix}(t),\label{eq:physfb}\\
\Theta_3(t)&=&\dfrac1L\int_0^L\!\!\int_0^1g_0(\eta)\,u(t,\xi,\eta)\dd\eta\dd\xi,\label{eq:physmean}\\
\begin{pmatrix}\Theta_4\\ \Theta_2\end{pmatrix}(t)&=&\dfrac1L\int_0^L\!\!\int_0^1 \begin{pmatrix}h_4(\eta)\\ h_2(\eta)\end{pmatrix}\phi(t,\xi,\eta)\dd\eta\dd\xi,\label{eq:physmean2}
\end{eqnarray}
\end{subequations}
applied to \eqref{grp:linu} on $\Omega_L$ with the wall conditions \eqref{grp:bcphys}, generates an analytic semigroup on $X$; for every initial field in $X$ the closed-loop solution exists and is unique, is real for real data, has for $t>0$ a pressure $p(\cdot,t)\in L^2(\Omega_L)$ with which \eqref{grp:linu} hold, and satisfies
\begin{equation}\label{eq:decayphys}
\|u(t)\|^2+\|V(t)\|^2+\|\phi(t)\|^2\le C\,e^{-2\omega t}\big(\|u(0)\|^2+\|V(0)\|^2+\|\phi(0)\|^2\big),\qquad t\ge0 ,
\end{equation}
the norms being those of $L^2(\Omega_L)$ and $C$ depending on the design and on the plant.
\end{theorem}

The kernels and the space $X$ are constructed in Section \ref{sec:main}, where Theorem \ref{thm:phys1} restates Theorem \ref{thm:exist} for the explicit kernels. The construction is per wavenumber, on the plant of Section \ref{sec:plant}.

\section{Plant per wavenumber and its four wall functionals}\label{sec:plant}

With Fourier components $f(k,y,t)=\int_0^Lf(t,x,y)e^{-2\pi ikx}\dd x$, $k\in\mathbb Z/L$, the linearized system \eqref{grp:linu}--\eqref{grp:bcphys} applies verbatim per wavenumber. Since $\ph'(0)=\ph'(1)=0$, the pressure conditions at the walls are those of \cite[Section 2]{NSF26} with the single addition $\gamma\hat{\mathcal M}\Theta_c$ at $y=1$. Taking the Laplacian of \eqref{eq:linV}, eliminating $p$, and Fourier transforming in $x$ ($\partial_x\mapsto2\pi ki$, $\Lap\coloneqq\partial_{yy}-4\pi^2k^2$) gives, per wavenumber $k\ne0$,
\begin{subequations}\label{grp:pV}
\begin{eqnarray}
\Lap V_t&=&\mathcal L_kV-4\pi^2k^2\gamma\,\ph'\mu,\qquad
\mathcal L_k\coloneqq\dfrac1{Re}\Lap^2+8\pi ki\,y(y-1)\Lap-16\pi ki,\label{eq:pV}\\
\phi_t&=&\rho_0\Lap\mu+8\pi ki\,y(y-1)\phi-\ph'V,\qquad \mu=\cM\phi\coloneqq-\lambda^{-1}\Lap\phi+a\phi,\label{eq:pphi}\\
V(0)&=&V_y(0)=0,\qquad V(1)=V_c,\qquad V_y(1)=-2\pi ki\,U_c,\label{eq:pbc}\\
\phi_y(0)&=&\phi_{yyy}(0)=0,\qquad \phi_y(1)=\Theta_c,\qquad \phi_{yyy}(1)=J_c,\label{eq:pbc2}
\end{eqnarray}
\end{subequations}
and $u=V_y/(-2\pi ki)$; $\cM$ is the linearization of $\mathcal M$ in \eqref{eq:CH} about $\ph$ at wavenumber $k$, as $\Lap$ is of $\Delta$. The immiscibility
\begin{equation}\label{eq:lambda}
\lambda\coloneqq\dfrac1{\varepsilon^2}
\end{equation}
is the antidiffusion of the phase block: at a mixed equilibrium, where $a<0$ is constant, \eqref{eq:pphi} after the time rescaling $\tau=\rho_0\varepsilon^2t$ reads $\phi_\tau=-\Lap^2\phi-\lambda|a|\Lap\phi+\dots$, the linear Kuramoto--Sivashinsky equation with antidiffusion $\lambda|a|$, and the number of unstable phase modes per wavenumber grows like $\sqrt\lambda$. Thin interfaces are strongly immiscible; $\lambda$ plays for the phase block the role that $Re$ plays for the velocity block. Each block is fourth order in $y$ with two Cauchy data clamped at $y=0$ and two free at $y=1$: the actuation of two fourth-order operators at one end. The chemical-potential flux at the actuated wall is $\mu_y(1)=-\varepsilon^2J_c+(4\pi^2k^2\varepsilon^2+a(1))\Theta_c$, since $a'(1)=0$; the pair $(\Theta_c,J_c)$, contact angle and third derivative, is an invertible triangular change of inputs away from the pair contact angle and chemical-potential flux, and $J_c$ is called the phase-flux input in that sense.

Notation, used throughout: $\ipL\cdot\cdot$ is the $L^2(0,1)$ inner product, conjugate-linear in its second slot, and $\|\cdot\|$ the $L^2(0,1)$ norm; $\Hk=H^1_0(0,1)$ with $\ip VW=\ipL{V_y}{W_y}+4\pi^2k^2\ipL VW$, so that $\|u\|^2+\|V\|^2=\|V\|_k^2/(4\pi^2k^2)$; $\mathcal D\coloneqq H^3\cap H^2_0$; $S_kV\coloneqq\frac1{Re}\Lap^{-1}\Lap^2V$, $B_kV\coloneqq\Lap^{-1}(8\pi ki\,y(y-1)\Lap V-16\pi ki\,V)$ and $A_k\coloneqq S_k+B_k$ on $\mathcal D$, the Stokes, advection, and velocity plant operators of \cite[Definition 1]{NSF26}, with $\Lap^{-1}$ the Dirichlet inverse; $e_n,\lambda_n$ the Stokes eigenpairs; $\alpha[\zeta]\coloneqq\overline{\zeta_{yy}(1)}/Re$, $\beta[\zeta]\coloneqq\overline{\zeta_{yyy}(1)}/Re$ the tangential and normal wall functionals; $\mathcal L^*_k\zeta\coloneqq\frac1{Re}\Lap^2\zeta-8\pi ki\Lap(y(y-1)\zeta)+16\pi ki\,\zeta$. The facts about the single-phase channel that the proofs use are the following, each with its place in \cite{NSF26}.

\begin{lemma}[Facts from the single-phase channel]\label{lem:ns}
(i) \cite[Proposition 3]{NSF26}: $\{e_n\}$ is an orthonormal basis of $\Hk$, $\lambda_n=-(\sigma_n^2+4\pi^2k^2)/Re$ with $\sigma_n=n\pi+O(1/n)$, the gaps satisfy $\lambda_n-\lambda_{n+1}\asymp n/Re$ and $|\lambda_j-\lambda_n|\ge c|j^2-n^2|/Re$, $\|e_n\|\asymp1/n$, $|\alpha[e_n]|\asymp|\beta[e_n]|\asymp n/Re$, and $\alpha[e_n]\ne0$ for every $n$.

(ii) \cite[Lemma 2]{NSF26}: for $W\in H^3$ with $W(0)=W_y(0)=0$ and $\zeta\in H^4\cap H^2_0$,
\begin{equation}\label{eq:vtrace}
\ipL{\mathcal L_kW}{\zeta}=W_y(1)\,\alpha[\zeta]-W(1)\,\beta[\zeta]+\ipL{W}{\mathcal L^*_k\zeta},
\end{equation}
and $A_k^*=\Lap^{-1}\mathcal L^*_k$ on $H^4\cap H^2_0$.

(iii) \cite[Propositions 2, 5]{NSF26}: $B_k$ is bounded on $\Hk$; $A_k$ generates an analytic semigroup on $\Hk$, with compact resolvent and $\sigma(A_k)\subset\{\Rea z\le\|B_k\|\}$; and the wall coefficients $\alpha,\beta$ of the high eigenvectors of $A_k^*$ are $\asymp n/Re$, nonzero.

(iv) \cite[Proposition 1]{NSF26}: if $z_*\in\sigma(A_k)$ has geometric multiplicity two, then $z_*$ is an eigenvalue of the closed loop under every linear feedback through one of the two velocity inputs alone.

(v) \cite[Lemmas 16, 17]{NSF26}: for $|k|\ge8Re$ and $V\in\mathcal D$, $\Rea\ip{A_kV}V\le-\|\Lap V\|^2/(2Re)$ and $|\Ima\ip{A_kV}V|\le\|\Lap V\|^2/(2Re)$, and $\|V\|_{H^3}\le C(1+|k|)^3(\|A_kV\|_k+\|V\|_k)$ with $C=C(Re)$.
\end{lemma}

\begin{definition}[State space and operators]\label{def:ops}
$\cX\coloneqq\Hk\times L^2(0,1)$, $\|(V,\phi)\|^2_{\cX}=\|V\|_k^2+\|\phi\|^2$. With $\mathcal D_\phi\coloneqq\{\phi\in H^4:\phi_y(0)=\phi_{yyy}(0)=\phi_y(1)=\phi_{yyy}(1)=0\}$,
\begin{equation}\label{eq:Cops}
D_k\phi\coloneqq-\rho_0\lambda^{-1}\Lap^2\phi,\qquad
C^0_k\phi\coloneqq\rho_0\Lap\cM\phi,\qquad
C_k\phi\coloneqq C^0_k\phi+8\pi ki\,y(y-1)\phi ,
\end{equation}
\begin{equation}\label{eq:cA}
\cA\coloneqq\begin{pmatrix}A_k&-4\pi^2k^2\gamma\,\Lap^{-1}\ph'\cM\\[2pt]-\ph'&C_k\end{pmatrix},\qquad
\cS\coloneqq\begin{pmatrix}S_k&0\\0&C^0_k\end{pmatrix},\qquad
\cB\coloneqq\cA-\cS ,
\end{equation}
\begin{equation}\label{eq:cSo}
\cSo\coloneqq\begin{pmatrix}S_k&0\\0&D_k\end{pmatrix},
\end{equation}
with $\mathcal D(\cA)=\mathcal D(\cS)=\mathcal D(\cSo)=\mathcal D\times\mathcal D_\phi$, $\mathcal D=H^3\cap H^2_0$.
\end{definition}

\begin{lemma}[Phase trace identity]\label{lem:ptrace}
For $\phi\in H^4$ with $\phi_y(0)=\phi_{yyy}(0)=0$ and $\psi\in\mathcal D_\phi$,
\begin{equation}\label{eq:ptrace}
\ipL{\rho_0\Lap\cM\phi}{\psi}=\ipL{\phi}{\rho_0\cM\Lap\psi}
+\phi_y(1)\,\omega_1[\psi]+\phi_{yyy}(1)\,\omega_2[\psi],
\end{equation}
\begin{equation}\label{eq:omega}
\omega_1[\psi]\coloneqq\rho_0\Big[\big(8\pi^2k^2\varepsilon^2+a(1)\big)\overline{\psi(1)}-\varepsilon^2\,\overline{\psi_{yy}(1)}\Big],
\qquad
\omega_2[\psi]\coloneqq-\rho_0\varepsilon^2\,\overline{\psi(1)} .
\end{equation}
\end{lemma}

The four wall functionals of the coupled plant are $\alpha,\beta$ (tangential and normal velocity) and $\omega_1,\omega_2$ (contact angle and phase flux); the coupling contributes no boundary terms. $\cA$ is the plant \eqref{eq:pV}--\eqref{eq:pphi} with all four wall inputs zero.

\section{Explicit controller and stabilization theorems}\label{sec:main}

\subsection{Explicit controller}

In this section we present the full and explicit design of the feedback laws for the CHNS system \eqref{grp:linu}, \eqref{grp:bcphys}. While fully aware that the motivation for these designs resides in the later Sections \ref{sec:design} and \ref{sec:phys}, the control algorithm, as the paper's central object, is stated upfront; the objects it uses are defined in this subsection, in the order in which they are computed, and the computation itself is collected in Table \ref{tab:pipeline} at the end of Section \ref{sec:design}.

The feedback \eqref{eq:physfb} is designed, and analyzed, per wavenumber; every object of this section depends on $k$, the low block, its projection and its dimension $d$ included, and the dependence is suppressed while $k$ is fixed. The Fourier coefficient of \eqref{eq:physfb} at a wavenumber $k\ne0$ of the band is
\begin{equation}\label{eq:controller}
\begin{pmatrix}V_c(k,t)\\[2pt] J_c(k,t)\\[2pt] U_c(k,t)\\[2pt] \Theta_c(k,t)\end{pmatrix}
=\begin{pmatrix}1&&&\\&1&&\\&&\dfrac{i}{2\pi k}&\\&&&1\end{pmatrix}
\int_0^1\begin{pmatrix}g_1(y)&h_1(y)\\ g_2(y)&h_2(y)\\ g_3(y)&h_3(y)\\ g_4(y)&h_4(y)\end{pmatrix}
\begin{pmatrix}V(k,y,t)\\ \phi(k,y,t)\end{pmatrix}\dd y .
\end{equation}
with eight gain functions $g_1,h_1,\dots,g_4,h_4\in L^2(0,1)$ of $y$, computed once, offline, from the plant data; the kernels of \eqref{eq:physfb} are the syntheses of these gain functions over the band, \eqref{eq:synth} in Theorem \ref{thm:phys1}, which are real (Lemma \ref{lem:reality}), and the mean-mode gains of \eqref{eq:physmean}--\eqref{eq:physmean2} are the case $k=0$. Off the band the inputs are zero.

In \eqref{eq:physfb} the four inputs enter alike. In the design they do not, and Table \ref{tab:inputs} is the architecture of \eqref{eq:controller}: two inputs, the tangential velocity $U_c$ and the contact angle $\Theta_c$, carry the stabilizing Fredholm feedback; the other two, the normal velocity $V_c$ and the phase flux $J_c$, carry only a pre-feedback of finite rank, in the sense of Heymann's lemma \cite{Heymann68}: it does not stabilize, it makes every mode controllable from the two Fredholm inputs. Accordingly \eqref{eq:controller} is the sum of two feedbacks, applied in two stages, with $\kappa_j[V,\phi]$ the pre-feedback part of row $j$ and $F_{\mathrm{NS}},F_{\mathrm{CH}}$ the Fredholm parts:
\begin{subequations}\label{grp:static}
\begin{eqnarray}
V_c&=&\kappa_{1}[V,\phi],\qquad
J_c=\kappa_{2}[V,\phi],\label{eq:static}\\
U_c&=&\dfrac{i}{2\pi k}\Big[\kappa_{3}[V,\phi]+F_{\mathrm{NS}}[V,\phi]\Big],\qquad
\Theta_c=\kappa_{4}[V,\phi]+F_{\mathrm{CH}}[V,\phi].\label{eq:fred}
\end{eqnarray}
\end{subequations}
The pre-compensated plant of Definition \ref{def:P} below is the plant under the pre-feedback alone, and the closed loop of Definition \ref{def:psi} is the plant under both. The gains are defined by \eqref{eq:gstatic}--\eqref{eq:gfred}.

\begin{table}[t]
\centering
\small
\begin{tabular}{@{}l>{\raggedright\arraybackslash}p{2.9cm}>{\raggedright\arraybackslash}p{3.9cm}>{\raggedright\arraybackslash}p{5.6cm}@{}}
\toprule
Input & Physical quantity & Wall condition at wavenumber $k$ & Part of \eqref{eq:controller} it carries \\
\midrule
$V_c$ & normal wall velocity & $V(1)=V_c$ in \eqref{eq:pbc} & pre-feedback only; $(g_1,h_1)$ is row $j=1$ of \eqref{eq:gstatic} \\
$J_c$ & phase flux, $\phi_{yyy}$ at the wall & $\phi_{yyy}(1)=J_c$ in \eqref{eq:pbc2} & pre-feedback only; $(g_2,h_2)$ is row $j=2$ of \eqref{eq:gstatic} \\
$U_c$ & tangential wall velocity & $V_y(1)=-2\pi ki\,U_c$ in \eqref{eq:pbc} & pre-feedback plus Fredholm feedback; row $j=3$ of \eqref{eq:gstatic} plus $(g^{\rm F}_3,h^{\rm F}_3)$ of \eqref{eq:gfred} \\
$\Theta_c$ & contact angle, $\phi_y$ at the wall & $\phi_y(1)=\Theta_c$ in \eqref{eq:pbc2} & pre-feedback plus Fredholm feedback; row $j=4$ of \eqref{eq:gstatic} plus $(g^{\rm F}_4,h^{\rm F}_4)$ of \eqref{eq:gfred} \\
\bottomrule
\end{tabular}
\caption{Architecture of the feedback \eqref{eq:controller}: the wall condition each input enters and the part of the feedback it carries. The Fredholm feedback goes through $U_c$ and $\Theta_c$, whose wall coefficients grow linearly in the joint spectral index \eqref{eq:bjoint}--\eqref{eq:bjoint2}; $V_c$ and $J_c$ carry only the finite-rank pre-feedback.}
\label{tab:inputs}
\end{table}

The two gain families are
\begin{equation}\label{eq:gstatic}
g_j=-\sum_{i\le d}(K_L)_{ji}\,\overline{\Lap\tilde Z_i},\qquad
h_j=\sum_{i\le d}(K_L)_{ji}\,\overline{\tilde\Phi_i},\qquad j=1,\dots,4 ,
\end{equation}
where $(\tilde Z_i,\tilde\Phi_i)_{i\le d}$ are the root vectors of $\cA^*$ inside $\Gamma_{\rm low}$ and $K_L\in\mathbb C^{4\times d}$ is the Heymann gain, both of Definition \ref{def:P} below; and
\begin{equation}\label{eq:gfred}
g^{\rm F}_{3}=-\sum_\nu f^1_\nu\,\overline{\Lap\tilde v^{(1)}_\nu},\quad
h^{\rm F}_{3}=\sum_\nu f^1_\nu\,\overline{\tilde v^{(2)}_\nu},\quad
g^{\rm F}_{4}=-\sum_\nu f^2_\nu\,\overline{\Lap\tilde v^{(1)}_\nu},\quad
h^{\rm F}_{4}=\sum_\nu f^2_\nu\,\overline{\tilde v^{(2)}_\nu},
\end{equation}
where $\tilde v_\nu=(\tilde v^{(1)}_\nu,\tilde v^{(2)}_\nu)$ is the basis of $Q_{G(\nu)}^*\cX'^*$ dual to $\{v_\nu\}$ of Definition \ref{def:psi} below inside each pair, and $f_\nu\in\mathbb C^2$ solves the coefficient system \eqref{eq:coef} of Definition \ref{def:psi} below. The sums run over the target poles; \eqref{eq:gstatic} is finite, \eqref{eq:gfred} converges in $L^2$ and is truncated at the index $n_*$ of Definition \ref{def:psi}, beyond which the system \eqref{eq:coef} is a contraction (Proposition \ref{prop:F}) and the tail is controlled by \eqref{eq:own}.

The objects in \eqref{eq:gstatic}--\eqref{eq:gfred} are defined next, in the order in which they are computed. $(\varphi^0_m,\delta^0_m)_{m\ge0}$ are the eigenpairs of the reference phase operator $C^0_k$ on $\mathcal D_\phi$, $\delta^0_m$ in decreasing order, $\varphi^0_m$ normalized in $L^2$, and $\tilde\varphi^0_m$ the biorthogonal family (Lemma \ref{lem:C0}: the spectrum is real, simple beyond an index $m_1$, and the two families are Riesz bases); the Stokes eigenpairs $(e_n,\lambda_n)$ are those of Section \ref{sec:plant}. The four boundary control operators $B_{V_c},B_{J_c},B_{U_c},B_{\Theta_c}$ are those for which the plant \eqref{eq:pV}--\eqref{eq:pbc2} with wall inputs reads $x_t=\mathcal A_{k,-1}x+B_{\rm all}(V_c,J_c,U_c,\Theta_c)^T$, $B_{\rm all}\coloneqq[B_{V_c}\ B_{J_c}\ B_{U_c}\ B_{\Theta_c}]$, the order of the rows of \eqref{eq:controller}, $\cA$ the plant with zero inputs of Definition \ref{def:ops}; their pairings with $\mathcal D(\cA^*)$ are the wall functionals $\beta,\omega_2,\alpha,\omega_1$, those of the velocity block by \eqref{eq:vtrace} and those of the phase block by \eqref{eq:ptrace}. The four boundary control operators take values in the extrapolation space $\mathcal X_{k,-1}$ of $\cA$, the completion of $\cX$ in the norm $\|(z_0-\cA)^{-1}\cdot\|$, and are given as follows: the trace map $(V,\phi)\mapsto(V(1),\phi_{yyy}(1),V_y(1),\phi_y(1))$ is bounded on $H^4\times H^4$, and for liftings $\ell_1,\dots,\ell_4\in H^4\times H^4$ with the $i$-th of these traces equal to one, the other three zero, and the clamps at $y=0$,
\begin{equation}\label{eq:Bcol}
(B_{\rm all})_i=\mathcal A_{k,-1}\ell_i-\mathcal A_{k,\max}\ell_i\in\mathcal X_{k,-1},\qquad i=1,\dots,4,
\end{equation}
where $\mathcal A_{k,\max}$ is the differential expression of $\cA$ on $H^4\times H^4$ without wall conditions; the right side does not depend on the choice of $\ell_i$. Every Riesz projection of $\cA$ or of $\cA'$ extends canonically to $\mathcal X_{k,-1}$, with the same finite-dimensional range when the range is finite-dimensional; throughout, the same symbol denotes the extension whenever its argument lies in $\mathcal X_{k,-1}$. In particular $PB_{\rm all}$, $Q_{\rm low}\BF$, $Q_{G_m}\BF$, and $\mathbb B_m$ are read in this sense, and Proposition \ref{prop:Bm} below is a statement about the extended projections.

\begin{definition}[Pre-feedback and pre-compensated plant]\label{def:P}
$\BF\coloneqq\big[\,B_{U_c}\ \ B_{\Theta_c}\,\big]$, the two-column boundary control operator of the tangential wall velocity and the contact angle, with wall functionals $\alpha$ and $\omega_1$. $P$ is the Riesz projection of $\cA$ for a contour $\Gamma_{\rm low}$ enclosing the eigenvalues of $\cA$ with $|z|\le N_0$ and no other, $N_0>0$ a design parameter, $X_L\coloneqq P\cX$, $d\coloneqq\dim X_L$, $A_L\coloneqq P\cA|_{X_L}$, $B_L\coloneqq PB_{\rm all}=P[B_{V_c}\ B_{J_c}\ B_{U_c}\ B_{\Theta_c}]$. Fix $d$ distinct points $\mu_1,\dots,\mu_d$ inside $\Gamma_{\rm low}$ and outside $\sigma(\cA)$, $c_b\in\mathbb C^2$ with $b\coloneqq P\BF c_b\ne0$, and a gain $K_L\in\mathbb C^{4\times d}$ for which $A'_L\coloneqq A_L+B_LK_L$ has the simple spectrum $\{\mu_1,\dots,\mu_d\}$, eigenvectors $x_1,\dots,x_d$, and $b$ as a cyclic vector; such $K_L$ exists (Proposition \ref{prop:low}). The pre-feedback functionals of \eqref{grp:static} are the rows of
\begin{equation}\label{eq:Ks}
K_{\rm s}\coloneqq K_L\,P ,
\end{equation}
so that $\kappa_j=\kappa_jP$, $j=1,\dots,4$.

With $h\in H^1(0,1)$ a fixed velocity lifting, $h(0)=0$, $h(1)=1$, $\kappa_1[h,0]\ne1$,
\begin{equation}\label{eq:Xi}
\Xi:\cX\to\cX',\qquad \Xi(V_0,\phi)\coloneqq\Big(V_0+\dfrac{\kappa_1[V_0,\phi]}{1-\kappa_1[h,0]}\,h,\ \phi\Big),
\end{equation}
where
\begin{equation}\label{eq:Xp}
\cX'\coloneqq\big\{(V,\phi)\in H^1(0,1)\times L^2(0,1):\ V(0)=0,\ V(1)=\kappa_1[V,\phi]\big\}
\end{equation}
is the state space of the closed loop, $\|(V,\phi)\|_{\cX'}\coloneqq\|\Xi^{-1}(V,\phi)\|_{\cX}$; the wall value $V(1)$ is a trace on $H^1$ and is built into the space, while $V_y(1)$ is not a trace on $H^1$ and is imposed through the domain of the operator, as the wall condition of $\cA'$.

$\cA'$ is the plant \eqref{eq:pV}--\eqref{eq:pphi} on $\cX'$, with the wall conditions $V_y(1)=\kappa_3[V,\phi]$, $\phi_{yyy}(1)=\kappa_2[V,\phi]$, $\phi_y(1)=\kappa_4[V,\phi]$ and the clamps at $y=0$; $\cB'$ is $\cB$ together with the finite-rank pre-feedback terms transported to $\cX$ by $\Xi$.
\end{definition}

\begin{definition}[Spectral clusters, cluster blocks, and target]\label{def:groups}
For $m\ge m_2$, $n(m)$ is the index of the velocity eigenvalue nearest to $\delta^0_m$ and $G_m\coloneqq\{\lambda_{n(m)},\delta^0_m\}$. Every other velocity eigenvalue with $|\lambda_n|>N_0$ is a singleton $\{\lambda_n\}$. The reference eigenvalues with $|\varsigma|\le N_0$ form the low block $G_{\rm low}$. For a target pole or a reference eigenvalue $\nu$, $G(\nu)$ is its cluster. Each cluster $G$ is enclosed by a contour $\Gamma_G$ enclosing no other reference eigenvalue, and $Q_G\coloneqq\frac1{2\pi i}\oint_{\Gamma_G}(z-\cA')^{-1}\dd z$, $Q^0_G\coloneqq\frac1{2\pi i}\oint_{\Gamma_G}(z-\cS)^{-1}\dd z$ are the Riesz projections of $\cA'$ and of $\cS$ for $\Gamma_G$, $Q_{\rm low}$ that of $\cA'$ for $\Gamma_{\rm low}$. For every cluster $G$, $M_G\coloneqq\cA'|_{Q_G\cX'}$; for $m\ge m_2$, $M_m\coloneqq M_{G_m}$ and $\mathbb B_m\coloneqq Q_{G_m}\BF$, a $2\times2$ matrix in the basis $\{Q_{G_m}\Xi e_{n(m)},\,Q_{G_m}\varphi^0_m\}$.

\begin{equation}\label{eq:target}
\widetilde{\cS}\coloneqq\begin{pmatrix}S_k-q_1&0\\0&C^0_k-q_2+P_{\rm low}\end{pmatrix},\qquad
\mathcal D(\widetilde\cS)=\mathcal D\times\mathcal D_\phi ,
\end{equation}
with
\begin{equation}\label{eq:Plow}
P_{\rm low}\coloneqq\sum_{m:\,|\delta^0_m|\le N_0}p_m\,\ipL{\cdot}{\tilde\varphi^0_m}\,\varphi^0_m,\qquad p_m\in\mathbb C,
\end{equation}
the $p_m$ chosen so that $\sigma(\widetilde\cS)$ is simple, i.e.\ the low phase target poles $\delta^0_m-q_2+p_m$ are distinct, distinct from the $\lambda_n-q_1$, and off $\{\delta^0_{m'}-q_2:|\delta^0_{m'}|>N_0\}$. Target poles: $\nu_n\coloneqq\lambda_n-q_1$ and $\nu'_m\coloneqq\delta^0_m-q_2$ for the high pairs; the finitely many low target poles are those of the low block of \eqref{eq:target}; $\tilde e_\nu$ is the target eigenvector of $\nu$.
\end{definition}

\begin{condition}[Design parameters]\label{cond:design}
The design parameters are restricted as follows.
\begin{enumerate}
\item[(i)] the velocity lifting $h\in H^1(0,1)$ has $h(0)=0$, $h(1)=1$, and $\kappa_1[h,0]\ne1$;
\item[(ii)] $N_0$, $m_2$ and the contours $\Gamma_G$ of Definition \ref{def:groups} are such that the contours are pairwise exterior, with $\sup_{\Gamma_G}\|\cB'(z-\cS)^{-1}\|\le\frac12$;
\item[(iii)] $q_1-\lambda_1\ge\omega$; $q_2-\max\sigma(C^0_k)\ge\omega$; $\lambda_n-q_1\ne\delta^0_m-q_2$ for all $n$ and all $m\ge m_2$; $\lambda_n-q_1\notin\sigma(\cA')\setminus\sigma(M_{G(\lambda_n)})$ and $\delta^0_m-q_2\notin\sigma(\cA')\setminus\sigma(M_{G_m})$ for all $n$ and all $m\ge m_2$; the low target poles are distinct, lie in $\rho(\cA')$, and have real parts $\le-\omega$.
\end{enumerate}
\end{condition}

\begin{definition}[Closed-loop eigenvectors, coefficient system, closed loop]\label{def:psi}
For $m\ge m_2$ and $\nu\in\{\nu_{n(m)},\nu'_m\}$: $v_\nu\coloneqq Q_{G_m}\Xi e_{n(m)}$ if $\nu=\nu_{n(m)}$, $v_\nu\coloneqq Q_{G_m}\varphi^0_m$ if $\nu=\nu'_m$, and
\begin{equation}\label{eq:cnu}
c_\nu\coloneqq\mathbb B_m^{-1}(\nu-M_m)v_\nu\in\mathbb C^2,
\qquad
\psi_\nu\coloneqq v_\nu+\big(\nu-\cA'\big)^{-1}\big|_{(I-Q_{G_m})\cX'}\,(I-Q_{G_m})\BF c_\nu .
\end{equation}
For a singleton $\{\lambda_n\}$: $v_{\nu_n}\coloneqq Q_{\{\lambda_n\}}\Xi e_n$, $c_{\nu_n}\coloneqq\big((\nu_n-\mu'_n)/\alpha'_n\big)(1,0)^T$ with $\mu'_n$ the eigenvalue of $\cA'$ inside $\Gamma_{\{\lambda_n\}}$ and $\alpha'_n$ the first entry of the $1\times2$ matrix $Q_{\{\lambda_n\}}\BF$ in the basis $Q_{\{\lambda_n\}}\Xi e_n$, and $\psi_{\nu_n}$ by the same formula. Assign to the low target poles $\nu_1,\dots,\nu_d$ the simple eigenvalues $\mu_1,\dots,\mu_d$ of $A'_L$ and set
\begin{equation}\label{eq:lowpsi}
\psi_{\nu_j}\coloneqq(\nu_j-\mu_j)\,(\nu_j-\cA')^{-1}\BF c_b,\qquad c_{\nu_j}\coloneqq(\nu_j-\mu_j)\,c_b,\qquad j=1,\dots,d .
\end{equation}

For $f=(f_G)_G$ with $f_G\in\mathcal L(Q_G\cX',\mathbb C^2)$ and $(\|f_G\|)\in\ell^2$, let $\mathcal C f\coloneqq\big((\mathcal Cf)_G\big)_G$ be defined on the basis $\{v_\nu\}_{\nu\in G}$ of $Q_G\cX'$ by
\begin{equation}\label{eq:coef}
(\mathcal Cf)_{G}(v_\nu)\coloneqq\sum_{G'\ne G}f_{G'}\big(w_{\nu,G'}\big),\qquad
w_{\nu,G'}\coloneqq(\nu-M_{G'})^{-1}Q_{G'}\BF c_\nu,\qquad \nu\in G ,
\end{equation}
and $c\coloneqq(c_\nu)_\nu$ read as the element of the same space with $c_G(v_\nu)=c_\nu$. For a cluster $G$ let $n(G)\coloneqq n(m)$ if $G=G_m$ and $n(G)\coloneqq n$ if $G=\{\lambda_n\}$. Let $n_*$ be such that the block of $\mathcal C$ on the clusters with $n(G)\ge n_*$ has Hilbert--Schmidt norm less than one (such $n_*$ exists, Proposition \ref{prop:F}(i)), and, with the subscripts denoting the low/high splitting of the clusters at $n_*$,
\begin{equation}\label{eq:Sigma}
\Sigma\coloneqq I+\mathcal C_{ll}-\mathcal C_{lh}(I+\mathcal C_{hh})^{-1}\mathcal C_{hl}.
\end{equation}
For $f$ solving $(I+\mathcal C)f=c$, $F\coloneqq(F_{\mathrm{NS}},F_{\mathrm{CH}})\coloneqq\sum_Gf_G\,Q_G$.

$A_F$ is the plant \eqref{eq:pV}--\eqref{eq:pphi} on $\cX'$ with the wall conditions \eqref{grp:static}: the closed loop at wavenumber $k$.
\end{definition}

\subsection{Transformation, target, and stabilization theorem}

The closed-loop state is transformed by the $2\times2$ Fredholm transformation
\begin{equation}\label{eq:transfphys}
\begin{pmatrix}\tV\\\tphi\end{pmatrix}(y)=\begin{pmatrix}V\\\phi\end{pmatrix}(y)-\int_0^1\begin{pmatrix}K^{11}&K^{12}\\K^{21}&K^{22}\end{pmatrix}(y,\eta)\begin{pmatrix}V\\\phi\end{pmatrix}(\eta)\,\dd\eta
\end{equation}
onto the target
\begin{subequations}\label{grp:talpha}
\begin{eqnarray}
\Lap\tV_t&=&\dfrac1{Re}\Lap^2\tV-q_1\Lap\tV,\qquad \tV(0)=\tV_y(0)=\tV(1)=\tV_y(1)=0,\label{eq:talpha}\\
\tphi_t&=&\rho_0\Lap\big(-\varepsilon^2\Lap\tphi+a\tphi\big)-q_2\tphi+P_{\rm low}\tphi,\qquad \tphi_y=\tphi_{yyy}=0\ \text{at }y=0,1,\label{eq:tbeta}
\end{eqnarray}
\end{subequations}
shifted Stokes and shifted phase reference systems: the plant with the mean flow and the coupling removed and the immiscibility retained. The kernels carry the gains at the actuated wall. Matching the four wall conditions of \eqref{grp:talpha} against those of \eqref{eq:pbc}--\eqref{eq:pbc2} in closed loop gives, for $j=1,2$,
\begin{subequations}\label{grp:kbc1}
\begin{eqnarray}
K^{1j}(0,\eta)&=&K^{1j}_y(0,\eta)=0,\qquad
\big(K^{11},K^{12}\big)(1,\eta)=\big(g_1,h_1\big)(\eta),\nonumber\\
\big(K^{11}_y,K^{12}_y\big)(1,\eta)&=&\big(g_3,h_3\big)(\eta),\label{eq:kbc1}\\
K^{2j}_y(0,\eta)&=&K^{2j}_{yyy}(0,\eta)=0,\qquad
\big(K^{21}_y,K^{22}_y\big)(1,\eta)=\big(g_4,h_4\big)(\eta),\nonumber\\
\big(K^{21}_{yyy},K^{22}_{yyy}\big)(1,\eta)&=&\big(g_2,h_2\big)(\eta):\label{eq:kbc2}
\end{eqnarray}
\end{subequations}
the eight gain functions of \eqref{eq:controller} are the wall traces of the four kernels, as in the Volterra designs. The interior equations are Proposition \ref{prop:kernel} below; they are not used in the proofs, which construct the transformation from spectral data.

Given a rate $\omega$, the feedback acts on the finitely many wavenumbers of the band $\mathcal B$, those whose open-loop decay is not already at least $\omega$.

\begin{condition}[Band]\label{cond:band}
The band bound $\bar k>0$ is chosen so large that the viscous decay dominates the mean flow, the phase dissipation dominates the antidiffusion, both decay rates exceed $\omega$, and the coupling is a small perturbation of the two:
\begin{subequations}\label{grp:K}
\begin{eqnarray}
\bar k&\ge&8Re,\qquad 2\pi^2\bar k^2\ge\lambda\|a\|_\infty,\qquad \pi^2\bar k^2\ge\omega Re,\qquad 6\rho_0\pi^4\bar k^4\ge\lambda\omega,\label{eq:K}\\
\rho_0\pi^3\bar k^3&\ge&\lambda,\qquad
\pi^2\bar k^2\ge\dfrac{2\lambda Re}{\rho_0}\,c_{\bar k}^2,\qquad
c_{\bar k}\coloneqq\|\ph'\|_\infty\Big(\dfrac\gamma\lambda+\dfrac{\gamma\|a\|_\infty+1}{4\pi^2\bar k^2}\Big).\label{eq:K2}
\end{eqnarray}
\end{subequations}
The band is then the set $\mathcal B\coloneqq\{k\in\mathbb Z/L:\ |k|<\bar k\}$ of wavenumbers below the bound; the feedback acts on $\mathcal B$ and on nothing else.
\end{condition}

At $k=0$ incompressibility forces $V\equiv0$ and the two fields decouple: the streamwise mean $u_0$ obeys $u_t=\dfrac1{Re}u_{yy}$, $u(0)=0$, $u(1)=U_c(0,t)$, and the phase mean $\phi_0$ obeys
\begin{subequations}\label{grp:phi0}
\begin{eqnarray}
\phi_t&=&\rho_0\,\partial_{yy}\big(-\varepsilon^2\phi_{yy}+a\phi\big),\label{eq:phi0}\\
\phi_y(0)&=&\phi_{yyy}(0)=0,\qquad \phi_y(1)=\Theta_c(0,t),\qquad \phi_{yyy}(1)=J_c(0,t).\label{eq:phi0bc}
\end{eqnarray}
\end{subequations}
Both means are stabilized by the design of Definitions \ref{def:P}--\ref{def:psi} applied to one block alone. The streamwise mean has the single input $U_c$ and needs no pre-feedback, its spectrum $\{-n^2\pi^2/Re\}$ being simple with every mode reached by $U_c$; its target is $u_t=\frac1{Re}u_{yy}-c_0u$ under $u(0)=u(1)=0$, $c_0\ge\omega$, and its Fredholm gain is $g_0\in L^2(0,1)$. The phase mean has the two inputs $\Theta_c,J_c$, which carry the pre-feedback and, through the fixed combination $c_b\in\mathbb C^2$, $c_b^1\ne0$, one scalar Fredholm functional with gain $h_0\in L^2(0,1)$ (Lemma \ref{lem:sector}(i)). The closed-loop blocks are $A_F(k)$ of Definition \ref{def:psi} for $k\in\mathcal B\setminus\{0\}$, the two mean blocks at $k=0$, and the uncontrolled blocks $\cA(k)$ of Definition \ref{def:ops} for $|k|\ge\bar k$.

\begin{definition}[Physical state space and generator]\label{def:X}
$X$ is the space of triples $(u,V,\phi)\in L^2(\Omega_L)^3$ whose modes satisfy: for $k\in\mathcal B\setminus\{0\}$, $(V_k,\phi_k)\in\cX'(k)$ with $u_k=V_{k,y}/(-2\pi ki)$; at $k=0$, $V_0=0$; for $|k|\ge\bar k$, $V_k\in\Hk$ and $u_k=V_{k,y}/(-2\pi ki)$; with $\|(u,V,\phi)\|_X^2\coloneqq\|u\|^2+\|V\|^2+\|\phi\|^2$. $A_X$ is the modal direct sum of the closed-loop blocks $A_F(k)$, $k\in\mathcal B\setminus\{0\}$, the two closed-loop mean blocks at $k=0$, and the uncontrolled blocks $\cA(k)$, $|k|\ge\bar k$, with $\mathcal D(A_X)$ the set of $w\in X$ whose modes lie in the block domains with square-summable block images.
\end{definition}

\begin{theorem}[Rapid stabilization of the linearized two-phase channel]\label{thm:phys1}
Let $Re>0$, $L>0$, $\gamma,\rho_0,\lambda>0$, a stratified equilibrium $\ph$, and a decay rate $\omega>0$ be given. Let $\mathcal B$ be the band of Condition \ref{cond:band}, let the gains $g_m(k,\cdot),h_m(k,\cdot)$ of \eqref{eq:controller} be given by \eqref{eq:gstatic}--\eqref{eq:gfred} at every $k\in\mathcal B\setminus\{0\}$, with shifts and low target poles admissible in the sense of Condition \ref{cond:design}(iii) and Proposition \ref{prop:F}(iii), which exist, and let the gain kernels of \eqref{eq:physfb} be their syntheses
\begin{equation}\label{eq:synth}
\begin{pmatrix}\mathcal G^{V}_m\\ \mathcal G^{\phi}_m\end{pmatrix}(x,\eta)
=\dfrac1L\sum_{k\in\mathcal B\setminus\{0\}}e^{2\pi ikx}\,\varsigma_m(k)\begin{pmatrix}g_m(k,\eta)\\ h_m(k,\eta)\end{pmatrix},
\qquad \varsigma_3(k)=\dfrac{i}{2\pi k},\quad \varsigma_1=\varsigma_2=\varsigma_4=1,
\end{equation}
and the mean-mode gains of \eqref{eq:physmean}--\eqref{eq:physmean2} be the Fredholm gains $g_0$ and $(h_4,h_2)^T=c_bh_0$ of the two mean blocks. Then the kernels \eqref{eq:synth} are real, and the feedback \eqref{grp:physfb}, applied to \eqref{grp:linu} on $\Omega_L$ with the wall conditions \eqref{grp:bcphys}, generates an analytic semigroup on the space $X$ of Definition \ref{def:X}; for every initial field in $X$ the closed-loop solution exists and is unique, is real for real data, has for $t>0$ a pressure $p(\cdot,t)\in L^2(\Omega_L)$ with which \eqref{grp:linu} hold, and satisfies \eqref{eq:decayphys}.
\end{theorem}

Theorem \ref{thm:phys1} is Theorem \ref{thm:phys} of Section \ref{sec:phys}, where the band, the realness of the kernels \eqref{eq:synth}, the mean modes and the pressure are established, and Theorem \ref{thm:exist} is its consequence; both follow from the per-wavenumber statement, which the rest of the paper proves.

In the coordinates $(\widehat V,\phi)\coloneqq\Xi^{-1}(V,\phi)=(V-V(1)h,\phi)$, $\Xi$ of \eqref{eq:Xi}, and with $\mathcal E_k\widehat V\coloneqq(-\Lap)^{1/2}\widehat V$ (Dirichlet), for which $\|\mathcal E_k\widehat V\|=\|\widehat V\|_k$, the transformation \eqref{eq:transfphys} reads
\begin{equation}\label{eq:transf}
\begin{pmatrix}\mathcal E_k\tV\\\tphi\end{pmatrix}(y)=\begin{pmatrix}\mathcal E_k\widehat V\\\phi\end{pmatrix}(y)-\int_0^1\begin{pmatrix}\mathcal K^{11}&\mathcal K^{12}\\\mathcal K^{21}&\mathcal K^{22}\end{pmatrix}(y,\eta)\begin{pmatrix}\mathcal E_k\widehat V\\\phi\end{pmatrix}(\eta)\,\dd\eta .
\end{equation}
The rescaling by $\mathcal E_k$ is what makes the kernels square integrable: the velocity lives in $\Hk$, and $\mathcal E_k$ is the isometry of $\Hk$ onto $L^2$ under which a Hilbert--Schmidt operator on $\Hk$ becomes an integral operator with an $L^2((0,1)^2)$ kernel; the kernel matrix $(\mathcal K^{ij})$ is that of $\operatorname{diag}(\mathcal E_k,I)\,T\Xi\,\operatorname{diag}(\mathcal E_k^{-1},I)-I$, since $\big(\operatorname{diag}(\mathcal E_k,I)\,T\Xi\,\operatorname{diag}(\mathcal E_k^{-1},I)-I\big)(\mathcal E_k\widehat V,\phi)=(\mathcal E_k\tV,\tphi)-(\mathcal E_k\widehat V,\phi)$, where $T$ is the transformation of the next theorem.

\begin{theorem}[Rapid stabilization of the coupled channel at wavenumber $k$]\label{thm:main}
Fix $k\ne0$, $Re>0$, $\gamma,\rho_0,\lambda>0$, a stratified equilibrium $\ph$, and a decay rate $\omega>0$. Let the eight gain functions $g_1,h_1,\dots,g_4,h_4$ of \eqref{eq:controller} be given by \eqref{eq:gstatic}--\eqref{eq:gfred}, with shifts $q_1,q_2$ and low target poles admissible in the sense of Condition \ref{cond:design}(iii) and Proposition \ref{prop:F}(iii); such shifts and poles exist. Then $g_j,h_j\in L^2(0,1)$, and the closed loop \eqref{grp:pV}, \eqref{eq:controller} generates an analytic semigroup on the state space $\cX'$ of \eqref{eq:Xp}, and for every initial state in $\cX'$,
\begin{equation}\label{eq:decay}
\|u(t)\|^2+\|V(t)\|^2+\|\phi(t)\|^2\le C\,e^{-2\omega t}\big(\|u(0)\|^2+\|V(0)\|^2+\|\phi(0)\|^2\big),\qquad t\ge0 ,
\end{equation}
where $C$ depends on the design and on the plant. The transformation $T:\cX'\to\cX$, $(\tV,\tphi)=T(V,\phi)$, is bounded and boundedly invertible, $T-\Xi^{-1}$ is Hilbert--Schmidt, the operator $\operatorname{diag}(\mathcal E_k,I)\,T\Xi\,\operatorname{diag}(\mathcal E_k^{-1},I)$ differs from the identity by a Hilbert--Schmidt operator on $L^2\times L^2$ with kernel matrix $(\mathcal K^{ij})$, so that \eqref{eq:transf} holds, $T$ maps the closed loop onto the target \eqref{grp:talpha} with $P_{\rm low}$ of \eqref{eq:Plow}; and the closed-loop spectrum equals the target spectrum, $\{\lambda_n-q_1\}_{n\ge1}\cup\sigma(C^0_k-q_2+P_{\rm low})$, all eigenvalues simple with real parts $\le-\omega$.
\end{theorem}

Theorem \ref{thm:main} is proved at the end of Section \ref{sec:fredholm}. The proof constructs $F_{\mathrm{NS}},F_{\mathrm{CH}}$ spectrally; the kernels are those of the Hilbert--Schmidt operator and are not obtained from \eqref{eq:kpde1}--\eqref{eq:ksource}.

\begin{proposition}[Kernel system]\label{prop:kernel}
Let the kernels be smooth off the diagonal with the regularity of \cite{CoronLu2015}, and let $\mathcal M^{1j}$ be tied to $K^{1j}$ by
\begin{subequations}\label{grp:aux}
\begin{eqnarray}
\Lapv{\eta}\mathcal M^{1j}(y,\eta)&=&\Lapv{y}K^{1j}(y,\eta),\label{eq:aux}\\
\mathcal M^{1j}(y,0)&=&\mathcal M^{1j}_\eta(y,0)=\mathcal M^{1j}(y,1)=\mathcal M^{1j}_\eta(y,1)=0,\label{eq:auxbc}
\end{eqnarray}
\end{subequations}
compatible when $\Lapv{y}K^{1j}(y,\cdot)$ is orthogonal to $\cosh(2\pi k\cdot)$ and to $\sinh(2\pi k\cdot)$. Then \eqref{eq:transfphys} maps the closed loop \eqref{grp:pV}, \eqref{eq:controller} to the target \eqref{grp:talpha} if and only if, on $(0,1)^2$ and in the sense of distributions,
\begin{subequations}\label{grp:kpde1}
\begin{eqnarray}
\lefteqn{\dfrac1{Re}\Lapv{\eta}^2\mathcal M^{1j}+\Lapv{\eta}\big(8\pi ki\,\eta(\eta-1)\mathcal M^{1j}\big)-16\pi ki\,\mathcal M^{1j}
+q_1\Lapv{\eta}\mathcal M^{1j}-\dfrac1{Re}\Lapv{y}^2K^{1j}}\nonumber\\
&&-4\pi^2k^2\gamma\,\mathcal M_{k,\eta}\big(\ph'(\eta)\mathcal M^{1(3-j)}\big)\,\big|_{j=2}
-\ph'(\eta)\,K^{12}\big|_{j=1}\nonumber\\
&&+\sum_{m=1}^4\varrho^{1}_m(y)\,g_m(\eta)\big|_{j=1}+\sum_{m=1}^4\varrho^{1}_m(y)\,h_m(\eta)\big|_{j=2}\ =\ S^{1j},\label{eq:kpde1}\\
\lefteqn{\rho_0\,\mathcal M_{k,\eta}\Lapv{\eta}K^{2j}+q_2K^{2j}-P_{\rm low}K^{2j}
-\Lapv{\eta}\big(8\pi ki\,\eta(\eta-1)K^{2j}\big)
-\rho_0\Lapv{y}\mathcal M_{k,y}K^{2j}}\nonumber\\
&&-4\pi^2k^2\gamma\,\mathcal M_{k,\eta}\big(\ph'(\eta)\mathcal M^{2(3-j)}\big)\big|_{j=2}
-\ph'(\eta)K^{22}\big|_{j=1}\nonumber\\
&&+\sum_{m=1}^4\varrho^{2}_m(y)\,g_m(\eta)\big|_{j=1}+\sum_{m=1}^4\varrho^{2}_m(y)\,h_m(\eta)\big|_{j=2}\ =\ S^{2j},\label{eq:kpde2}
\end{eqnarray}
\end{subequations}
together with \eqref{grp:kbc1} and \eqref{eq:aux}. Here $\varrho^i_m(y)$ are the coefficients with which the four wall traces $V(1),V_y(1),\phi_y(1),\phi_{yyy}(1)$ of the state appear after the integrations by parts in $\eta$ of row $i$, i.e.\ the $\eta=1$ traces $\dfrac1{Re}\mathcal M^{i1}_{\eta\eta\eta}(y,1)$, $-\dfrac1{Re}\mathcal M^{i1}_{\eta\eta}(y,1)$, $-\rho_0\varepsilon^2K^{i2}_{\eta\eta}(y,1)$, $-\rho_0\varepsilon^2K^{i2}(y,1)$; and the sources are
\begin{subequations}\label{grp:ksource}
\begin{eqnarray}
S^{11}&=&\big(8\pi ki\,y(y-1)+q_1\big)\Lapv{\eta}\delta(y-\eta)-16\pi ki\,\delta(y-\eta),\label{eq:ksource}\\
S^{22}&=&\big(q_2-P_{\rm low}\big)\delta(y-\eta),\qquad S^{12}=S^{21}=0 .\label{eq:ksource2}
\end{eqnarray}
\end{subequations}
The system \eqref{eq:kpde1}--\eqref{eq:ksource} is a formal transcription of the operator identities of Definition \ref{def:psi} and Proposition \ref{prop:inv}; the terms marked $|_{j=1}$, $|_{j=2}$ are present only in the indicated column.
\end{proposition}

\subsection{Four wall inputs}

This subsection shows that the four inputs together control every plant in the class, that neither phase input can be omitted, and that neither velocity input can be omitted wherever the Orr--Sommerfeld operator has a geometrically double eigenvalue, whose existence at some $(k,Re)$ is open \cite[Section 3.2]{NSF26}.

\begin{theorem}[Four inputs control every plant, and neither phase input can be omitted]\label{thm:four}
(i) Fix $k\ne0$ and the plant data. If $(\zeta,\psi)\in\ker(\cA^*-\bar z)$ satisfies $\alpha[\zeta]=\beta[\zeta]=\omega_1[\psi]=\omega_2[\psi]=0$, then $(\zeta,\psi)=0$. The set of states reachable from zero by the four wall inputs is dense in $\cX$, and every finite spectral block of $\cA$ is controllable from the four wall functionals.

(ii) There are a plant in the class and a wavenumber $k^*$ such that, for each of the two choices of three wall inputs that omit a phase input, there is a rate $\omega$ that no linear feedback through those three achieves at $k^*$. If the Orr--Sommerfeld operator has an eigenvalue of geometric multiplicity two at some $(k^*,Re^*)$, the same holds there for the two choices that omit a velocity input.
\end{theorem}

\begin{proof}[Proof of Theorem \ref{thm:four}(i)]
$\omega_2[\psi]=0$ gives $\psi(1)=0$, then $\omega_1[\psi]=0$ gives $\psi_{yy}(1)=0$; with $\psi_y(1)=\psi_{yyy}(1)=0$ all four Cauchy data of $\psi$ vanish at $y=1$; likewise $\zeta(1)=\zeta_y(1)=\zeta_{yy}(1)=\zeta_{yyy}(1)=0$. The adjoint system is an eighth-order linear ODE system in $y$ with smooth coefficients; zero Cauchy data at $y=1$ forces $(\zeta,\psi)\equiv0$. Density by Hahn--Banach and unique continuation for the adjoint, the route of \cite{FPZ95}, through the trace identities \eqref{eq:vtrace}, \eqref{eq:ptrace}; controllability of finite blocks by the Hautus test, which involves the eigenvectors of $\cA^*$ only.
\end{proof}

\begin{proof}[Proof of Theorem \ref{thm:four}(ii)]
At the uniform equilibrium $\ph\equiv\Phi_0$ the blocks decouple, and the phase block at wavenumber $k^*$ is $\phi_t=-\rho_0\varepsilon^2\Lap^2\phi-\rho_0\sigma\Lap\phi$, $\sigma=1-3\Phi_0^2$, under no-flux conditions, with eigenvalues $\rho_0[-\varepsilon^2\kappa_m^2+\sigma\kappa_m]$, $\kappa_m\coloneqq m^2\pi^2+4\pi^2k^{*2}$. Choose $\Phi_0,\varepsilon$ with $\sigma/\varepsilon^2=\kappa_r+\kappa_s$ for some $r\ne s$; then two eigenvalues coincide at $\rho_0\varepsilon^2\kappa_r\kappa_s>0$ with a two-dimensional eigenspace. If one phase input is omitted, the one that remains is a single boundary input of this block, the restriction of its feedback functional to the two-dimensional eigenspace has a nonzero kernel element $\varphi$, which satisfies the closed-loop wall conditions, and $e^{\rho_0\varepsilon^2\kappa_r\kappa_st}\varphi$ solves the closed loop for every feedback through the remaining three inputs. So no rate $\omega>0$ is achieved. If one velocity input is omitted at a $(k^*,Re^*)$ where the Orr--Sommerfeld operator has an eigenvalue $z_*$ of geometric multiplicity two, $z_*$ remains a closed-loop eigenvalue for every feedback through the remaining inputs by Lemma \ref{lem:ns}(iv), the phase inputs not entering the velocity block at a uniform equilibrium, so no rate $\omega>-\Rea z_*$ is achieved.
\end{proof}

\begin{remark}[Three inputs, one of them Fredholm]\label{rem:three}
With $U_c$ Fredholm and $V_c$ carrying only the pre-feedback, as in \cite{NSF26}, and a single phase input without a Fredholm part, stabilization is possible only at a rate determined by the spectrum, only for $\lambda$ of order one, so that finitely many phase modes are unstable and the finite-rank gain through one wall input stays bounded, and only for a Korteweg coefficient below a threshold set by the decay rates of the decoupled blocks, since the coupling is then treated as a perturbation rather than carried by the transformation. In that regime the phase block contributes finitely many mildly unstable modes to a velocity block that is already stabilized, and the two-phase problem adds nothing to the single-phase channel at high Reynolds number. The second Fredholm input is what removes the three restrictions.
\end{remark}

The four inputs are not interchangeable: which two carry the stabilizing feedback is decided by the growth of their wall coefficients along the joint spectrum (Corollary \ref{cor:channel}). What the pre-feedback achieves is the following, and it is what makes the Fredholm construction possible for every plant.

\begin{theorem}[Heymann pre-feedback makes every plant controllable from the two Fredholm inputs]\label{thm:spectral}
Let $k\ne0$ and the plant data be given. There is a pre-feedback gain $K_{\rm s}=K_LP$ of finite rank, supported on the low spectral subspace of the plant and acting through all four wall inputs, such that the pre-compensated operator $\cA'$ of Definition \ref{def:P} has the following properties, whatever multiplicities and Jordan chains the plant carries.
\begin{enumerate}
\item[(i)] Its low spectrum consists of $d$ prescribed simple eigenvalues, and $\BF c_b$ is a cyclic vector of the low block; its high spectrum is that of the plant, localized in nearest-neighbour pairs, one velocity eigenvalue with one phase eigenvalue.
\item[(ii)] Its root vectors are complete and the spectral subspaces of those pairs form a Riesz basis of subspaces of $\cX'$.
\item[(iii)] The two Fredholm inputs reach every pair: the $2\times2$ matrix $\mathbb B_m=Q_{G_m}\BF$ is invertible for all $m\ge m_2$, asymptotically diagonal, with $\|\mathbb B_m^{-1}\|\le C/n(m)$.
\end{enumerate}
\end{theorem}

Parts (i)--(iii) are Propositions \ref{prop:low}, \ref{prop:loc} and \ref{prop:Bm}. No hypothesis is placed on the plant: the exclusions of the design fall on the shifts and the low target poles (Condition \ref{cond:design}(iii), Proposition \ref{prop:F}(iii)), which the designer fixes before seeing the flow.

\section{Design per wavenumber: proof of Theorem \ref{thm:main}}\label{sec:design}

The computation of the gains \eqref{eq:gstatic}--\eqref{eq:gfred} has nine steps, collected in Table \ref{tab:pipeline} of Section \ref{sec:table}; Sections \ref{sec:ref}--\ref{sec:fredholm} establish, in order, what steps 1--9 assume. The ingredients specific to the coupled problem are the pairing of the two spectra, the two-input construction inside each pair, and the inversion of the resulting $2\times2$ Fredholm transformation.

\subsection{Reference spectra, joint index, and wall coefficients}\label{sec:ref}

Step 1 of Table \ref{tab:pipeline}: the two reference spectra and the wall functionals along them.

\begin{lemma}[Orders of the perturbation]\label{lem:orders}
On $\cX$: $B_k$, $\phi\mapsto8\pi ki\,y(y-1)\phi$, and $V\mapsto\ph'V$ ($\Hk\to L^2$) are bounded; $\phi\mapsto\Lap^{-1}\ph'\cM\phi$ is bounded $H^1\to\Hk$; $\rho_0\Lap(a\cdot)$ is relatively bounded of order $1/2$ with respect to $D_k$. For $z$ at distance $d$ from $\sigma(\cS)$,
\begin{equation}\label{eq:katobound}
\|\cB(z-\cS)^{-1}\|\le\dfrac{C}{d}+C\sup_m\dfrac{m}{|z-\delta^0_m|},
\end{equation}
$\delta^0_m$ the eigenvalues of $C^0_k$ of Lemma \ref{lem:C0}.
\end{lemma}

\begin{lemma}[Reference phase spectrum]\label{lem:C0}
(i) $D_k$ on $\mathcal D_\phi$ is self-adjoint and negative in $L^2$, with simple eigenpairs
\begin{equation}\label{eq:Dpairs}
\varphi_0\equiv1,\quad\varphi_m=\sqrt2\cos m\pi y\ (m\ge1),\qquad
\delta_m=-\rho_0\varepsilon^2\big(m^2\pi^2+4\pi^2k^2\big)^2 ,
\end{equation}
gaps $4\rho_0\varepsilon^2\pi^4m^3(1+O(1/m))$, and, for $m\ge1$,
\begin{equation}\label{eq:bW}
\omega_1[\varphi_m]=\sqrt2(-1)^m\rho_0\Big[\varepsilon^2\pi^2\big(m^2+8k^2\big)+a(1)\Big],\qquad
\omega_2[\varphi_m]=-\sqrt2(-1)^m\rho_0\varepsilon^2 .
\end{equation}

(ii) $C^0_k$ is self-adjoint in $H^{-1}$ (Neumann); its spectrum is real, every eigenvalue has finite multiplicity, at most finitely many eigenvalues are nonnegative, at most finitely many are multiple, and
\begin{equation}\label{eq:d0}
\delta^0_m=\delta_m-\rho_0\pi^2m^2\bar a+O(m),\qquad\bar a\coloneqq\int_0^1a\,\dd y ,
\end{equation}
simple for $m\ge m_1$. Its eigenvectors $\varphi^0_m$, normalized in $L^2$ with $\ipL{\varphi^0_m}{\varphi_m}>0$, form a Riesz basis of $L^2$ with $\|\varphi^0_m-\varphi_m\|\le C/m$; the eigenvectors $\tilde\varphi^0_m$ of $(C^0_k)^*=\rho_0\cM\Lap$ normalized by $\ipL{\varphi^0_m}{\tilde\varphi^0_m}=1$ are its biorthogonal family, with $\|\tilde\varphi^0_m-\varphi_m\|\le C/m$; and, for $\chi_m\in\{\varphi^0_m,\tilde\varphi^0_m\}$,
\begin{equation}\label{eq:ptr}
\chi_m(1)=\sqrt2(-1)^m\big(1+O(1/m)\big),\qquad
\chi_{m,yy}(1)=-\sqrt2\pi^2m^2(-1)^m\big(1+O(1/m)\big),
\end{equation}
so that $\omega_i[\chi_m]=\omega_i[\varphi_m](1+O(1/m))$, $i=1,2$.
\end{lemma}

\begin{definition}[Joint index]\label{def:joint}
$\{\varsigma_j\}_{j\ge1}$ is the sequence $\{\lambda_n\}_{n\ge1}\cup\{\delta^0_m\}_{m\ge0}$ listed in decreasing order; $j(\lambda_n)$ and $j(\delta^0_m)$ are the positions.
\end{definition}

\begin{proposition}[Joint index and wall coefficients]\label{prop:joint}
The positions in the joint index are
\begin{equation}\label{eq:jidx}
j(\lambda_n)=n+O(\sqrt n),\qquad
j(\delta^0_m)=\pi\varepsilon\sqrt{\rho_0Re}\;m^2\,\big(1+O(1/m)\big),
\end{equation}
and, with $j$ the position of the eigenvalue in question, the wall coefficients are
\begin{subequations}\label{grp:bjoint}
\begin{eqnarray}
|\alpha[e_n]|&\asymp&|\beta[e_n]|\asymp\dfrac{j}{Re},\label{eq:bjoint}\\
|\omega_1[\tilde\varphi^0_m]|&=&\sqrt2\pi\,\varepsilon\sqrt{\dfrac{\rho_0}{Re}}\;j\,\big(1+O(1/m)\big),\label{eq:bjoint2}\\
|\omega_2[\tilde\varphi^0_m]|&=&\sqrt2\rho_0\varepsilon^2\big(1+O(1/m)\big).\label{eq:bjoint3}
\end{eqnarray}
\end{subequations}
\end{proposition}

\begin{corollary}[Fredholm inputs]\label{cor:channel}
The two wall inputs whose coefficients grow linearly in the joint index are the tangential wall velocity and the contact angle; the phase flux has bounded coefficients on the phase family, and the normal wall velocity has coefficients $\asymp j$ on the velocity family only.
\end{corollary}

\subsection{Pre-compensated plant and its localized spectrum}\label{sec:loc}

Steps 2--5 of Table \ref{tab:pipeline}: the pre-feedback is closed and the spectrum localized in pairs.

\begin{lemma}[Boundary-feedback realization and boundary isomorphism]\label{lem:real}
(i) Let $\mathcal K:\cX\to\mathbb C^4$ be bounded and let $\mathcal A_{\mathcal K}$ be the plant \eqref{eq:pV}--\eqref{eq:pphi} with the wall conditions $V(1)$, $\phi_{yyy}(1)$, $V_y(1)$, $\phi_y(1)$ given by the rows of $\mathcal K$ on the state, in the order $(V_c,J_c,U_c,\Theta_c)$ of \eqref{eq:controller} (the first row entering the state space as in \eqref{eq:Xp}); $\cA'$ and $A_F$ are the cases $\mathcal K=K_{\rm s}$ and $\mathcal K=K_{\rm s}+(0,0,F_{\mathrm{NS}},F_{\mathrm{CH}})^T$. Then
\begin{equation}\label{eq:real}
\mathcal D(\mathcal A_{\mathcal K})=\big\{x\in\cX:\ \mathcal A_{k,-1}x+B_{\rm all}\mathcal Kx\in\cX\big\},\qquad
\mathcal A_{\mathcal K}x=\mathcal A_{k,-1}x+B_{\rm all}\mathcal Kx ,
\end{equation}
where $\mathcal A_{k,-1}$ is the extension of $\cA$ to $\mathcal X_{k,-1}$.

(ii) Under Condition \ref{cond:design}(i) on the lifting $h$, the map $\Xi$ of \eqref{eq:Xi} built on $h$ is bounded and boundedly invertible, with $\Xi^{-1}(V,\phi)=(V-V(1)h,\phi)$, and $\Xi-I$ is of rank one. A lifting satisfying Condition \ref{cond:design}(i) exists.
\end{lemma}

\begin{proposition}[Low block by Heymann on the plant projection]\label{prop:low}
Let $P$, $\Gamma_{\rm low}$, $A_L$, $B_L$ and $b=P\BF c_b$ be those of Definition \ref{def:P}. $(A_L,B_L)$ is controllable. For any $d$ distinct points $\mu_1,\dots,\mu_d$ inside $\Gamma_{\rm low}$ and outside $\sigma(\cA)$ there is $K_L$ such that $b$ is a cyclic vector of $A'_L\coloneqq A_L+B_LK_L$ and $\sigma(A'_L)=\{\mu_1,\dots,\mu_d\}$, simple, with eigenvectors $x_1,\dots,x_d$. For this $K_L$: $(I-P)\cX$ is invariant under $\cA'$, on which $\cA'=\cA$; $\sigma(\cA')=\{\mu_j\}\cup\sigma\big(\cA|_{(I-P)\cX}\big)$; and the Riesz projection $Q_{\rm low}$ of $\cA'$ for $\Gamma_{\rm low}$ has range spanned by the eigenvectors
\begin{equation}\label{eq:graph}
y_j\coloneqq x_j+\Lambda x_j,\qquad
\Lambda x_j\coloneqq(\mu_j-A_H)_{-1}^{-1}\,(I-P_{-1})\,B_{\rm all}K_Lx_j,\qquad A_H\coloneqq\cA|_{(I-P)\cX},
\end{equation}
where $P_{-1}$ and $(\mu_j-A_H)^{-1}_{-1}$ are the extensions of $P$ and of the resolvent of $A_H$ to the extrapolation space $\mathcal X_{k,-1}$ of $\cA$, in which the boundary control operator $B_{\rm all}$ takes values. $\cA'|_{Q_{\rm low}\cX'}$ is similar to $A'_L$ by $x\mapsto x+\Lambda x$, and $Q_{\rm low}\BF c_b$ is a cyclic vector for it.
\end{proposition}

\begin{proposition}[Localization by nearest-neighbor pairs]\label{prop:loc}
There are $m_2,N_0$ and contours $\Gamma_G$ satisfying Condition \ref{cond:design}(ii), and for them:
\begin{enumerate}
\item[(i)] the algebraic multiplicity of $\cA'$ inside $\Gamma_G$ is $\#G$, and $\sigma(\cA')\subset\bigcup_G\operatorname{int}\Gamma_G$;
\item[(ii)]
\begin{equation}\label{eq:BM}
\|Q_{G_m}-Q^0_{G_m}\|\le\dfrac{C\,Re}{m},\qquad
\|Q_{\{\lambda_n\}}-Q^0_{\{\lambda_n\}}\|\le\dfrac{C\,Re}{\ell\,m}+\dfrac{C\,Re}{n},
\end{equation}
for a singleton $\lambda_n$ at $\ell$ velocity gaps from the nearest $\delta^0_m$, and $\sum_G\|Q_G-Q^0_G\|^2<\infty$.
\item[(iii)] The root vectors of $\cA'$ and of $\cA'^*$ are complete in $\cX'$.
\item[(iv)] $\{Q_G\cX'\}_G$ is a Riesz basis of subspaces of $\cX'$, $\dim Q_G\cX'=\#G$.
\item[(v)] There is $m_3$ such that for $m\ge m_3$: if $|(\lambda_n-q_1)-\delta^0_m|\le q_1+q_2+1$ or $|(\delta^0_m-q_2)-\lambda_n|\le q_1+q_2+1$, then $n=n(m)$, i.e.\ $\lambda_n$ and $\delta^0_m$ form the pair $G_m$. For every $\nu$ outside $G_{\rm low}$, $\dist\big(\nu,\sigma(\cA')\setminus G(\nu)\big)\ge c\,n/Re$.
\end{enumerate}
\end{proposition}

\subsection{Construction of the transformation pair by pair}\label{sec:groups}

Steps 6--7 of Table \ref{tab:pipeline}: the closed-loop eigenvectors are built cluster by cluster.

\begin{lemma}[Target basis and semigroup]\label{lem:tar}
The eigenvectors $\{\tilde e_\nu\}$ of $\widetilde\cS$ form a Riesz basis of $\cX$, and $\{\Xi\tilde e_\nu\}$ a Riesz basis of $\cX'$. Under Condition \ref{cond:design}(iii), $\widetilde\cS$ generates an analytic semigroup on $\cX$ with $\|e^{\widetilde\cS t}\|\le M_{\rm tar}e^{-\omega t}$, $M_{\rm tar}$ the Riesz constant of $\{\tilde e_\nu\}$.
\end{lemma}

Condition \ref{cond:design}(iii) is satisfiable. By Proposition \ref{prop:loc}(v), its fourth requirement holds automatically for all $n$ and $m$ beyond a threshold. The third and fourth requirements together exclude a countable union of affine lines in the $(q_1,q_2)$-plane, of the form $q_1-q_2=\lambda_n-\delta^0_m$, $q_1=\lambda_n-\mu'$, $q_2=\delta^0_m-\mu'$; this set has measure zero and empty interior, so admissible $(q_1,q_2)$ exist in every open subset of the region cut out by the rate requirements. Whether the excluded set is locally finite is not claimed: it would require that $\lambda_n-\delta^0_m$ leaves every bounded interval, an arithmetic property of the plant. Exact coincidences are avoided by the free choice of the shifts; no lower bound on near-coincidences is needed. Under Condition \ref{cond:design}(iii), every target pole $\nu$ lies in the resolvent set of $\cA'|_{(I-Q_{G(\nu)})\cX'}$, which is what the resolvents in Definition \ref{def:psi} require.

\begin{proposition}[Pair input matrix]\label{prop:Bm}
The pair input matrix is invertible:
\begin{equation}\label{eq:Bm}
\mathbb B_m=\begin{pmatrix}\alpha[e_{n(m)}]&0\\0&\omega_1[\tilde\varphi^0_m]\end{pmatrix}\big(I+o(1)\big),
\qquad
\|\mathbb B_m^{-1}\|\le\dfrac{C}{n(m)}\quad(m\ge m_2).
\end{equation}
\end{proposition}

\begin{proposition}[Closed-loop eigenvectors]\label{lem:eig}
(i) High clusters: $(\nu-\cA')\psi_\nu=\BF c_\nu$ for every high $\nu$, whether or not $\nu\in\sigma(M_{G(\nu)})$;
\begin{equation}\label{eq:own}
|c_\nu|\le C\,\dfrac{q+1}{n(m)},\qquad q\coloneqq\max(q_1,q_2);
\end{equation}
\begin{equation}\label{eq:other}
\|\psi_\nu-v_\nu\|^2_{\cX'}\le C\,(C_q+Re^2)\,|c_\nu|^2 ;
\end{equation}
and $\sum_\nu\|\psi_\nu-\Xi\tilde e_\nu\|^2<\infty$.

(ii) Low cluster: $\{Q_{\rm low}\psi_{\nu_j}\}_{j\le d}$ is a basis of $Q_{\rm low}\cX'$ for distinct $\nu_j\in\rho(\cA')$; $\psi_{\nu_j}$ and $c_{\nu_j}$ are analytic in $(\nu_j)$; and as $\nu_j\to\mu_j$, $\psi_{\nu_j}$ tends to a nonzero element of the root space of $\mu_j$ while $c_{\nu_j}\to0$.
\end{proposition}

\subsection{Feedback, transformation, closed loop}\label{sec:fredholm}

Steps 8--9 of Table \ref{tab:pipeline}: the coefficient system is solved, and the transformation is inverted.

\begin{definition}[Inverse transformation]\label{def:R}
$R\coloneqq(I+H)\Xi:\cX\to\cX'$, where $H$ is the operator on $\cX'$ with $H\Xi\tilde e_\nu\coloneqq\psi_\nu-\Xi\tilde e_\nu$ on the Riesz basis $\{\Xi\tilde e_\nu\}$ of $\cX'$ (Lemma \ref{lem:tar}); thus $R\tilde e_\nu=\psi_\nu$ for every target pole $\nu$.
\end{definition}

\begin{proposition}[Explicit feedback]\label{prop:F}
The coefficient system has the following properties.
\begin{enumerate}
\item[(i)] $\mathcal C$ is Hilbert--Schmidt, and its block on the pairs with $n(G)\ge n_*$ has Hilbert--Schmidt norm less than one once $n_*\ge n_*(q,Re)$.
\item[(ii)] $I+\mathcal C$ is invertible if and only if the finite matrix $\Sigma$ of \eqref{eq:Sigma} is invertible.
\item[(iii)] $\det\Sigma$ is analytic on the connected open set $\Omega\subset\mathbb C^d$ of configurations $(\nu_1,\dots,\nu_d)$ with $\nu_j\notin\sigma(\cA')\cup\{\lambda_n-q_1\}_{n\ge1}\cup\{\delta^0_m-q_2\}_{m\ge m_2}$ and $\nu_i\ne\nu_j$, and is not identically zero; for every $\omega$, the open set $\Omega\cap\{\Rea\nu_j<-\omega\ \forall j\}$ contains configurations with $\det\Sigma\ne0$.
\item[(iv)] For such configurations, $f=(I+\mathcal C)^{-1}c\in\ell^2$, $F$ is bounded on $\cX'$, and $F\psi_\nu=c_\nu$ for every target pole $\nu$.
\end{enumerate}
\end{proposition}

Let $\Psi(z)\coloneqq(z-\cA')^{-1}\BF$ for $z\in\rho(\cA')$.

\begin{proposition}[Closed loop and invertibility of the transformation]\label{prop:inv}
(i) $A_F$ is closed with compact resolvent; $(z-A_F)^{-1}=(z-\cA')^{-1}+\Psi(z)\big(I-F\Psi(z)\big)^{-1}F(z-\cA')^{-1}$ for $z\in\rho(\cA')$ with $\det(I-F\Psi(z))\ne0$; $\|\Psi(z)\|\to0$ as $z\to+\infty$ along the reals; every sufficiently large real $z$ lies in $\rho(A_F)\cap\rho(\widetilde\cS)$; and $\psi_\nu\in\mathcal D(A_F)$ with $A_F\psi_\nu=\nu\psi_\nu$ for every target pole $\nu$.

(ii) $R$ is bounded, Fredholm of index zero, and invertible. $\{\psi_\nu\}$ is a Riesz basis of $\cX'$; $T\coloneqq R^{-1}$ satisfies $T\psi_\nu=\tilde e_\nu$ and $T-\Xi^{-1}=-R^{-1}(R-\Xi)\Xi^{-1}$ is Hilbert--Schmidt; $A_F=R\,\widetilde\cS\,R^{-1}$; $\sigma(A_F)=\sigma(\widetilde\cS)$.
\end{proposition}

\begin{proof}[Proof of Proposition \ref{prop:inv}(ii)]
$H$ is Hilbert--Schmidt by Proposition \ref{lem:eig}, so $R=\Xi+H\Xi$ is bounded and Fredholm of index zero by Lemma \ref{lem:real}(ii), and it suffices to show $\ker R=\{0\}$. On finite combinations of $\{\tilde e_\nu\}$, $A_FR\tilde e_\nu=A_F\psi_\nu=\nu\psi_\nu=R\widetilde\cS\tilde e_\nu$ by Proposition \ref{prop:inv}(i); finite combinations are a core for $\widetilde\cS$, $A_F$ is closed and $R$ bounded, so $R\mathcal D(\widetilde\cS)\subset\mathcal D(A_F)$ and $A_FR=R\widetilde\cS$ on $\mathcal D(\widetilde\cS)$. For a common resolvent point $z$ (Proposition \ref{prop:inv}(i)), $R(z-\widetilde\cS)^{-1}=(z-A_F)^{-1}R$. Hence $\ker R$ is invariant under $(z-\widetilde\cS)^{-1}$ and finite-dimensional. If nonzero, it contains an eigenvector of the injective compact operator $(z-\widetilde\cS)^{-1}$, i.e.\ some $\tilde e_\nu$, since $\widetilde\cS$ has simple spectrum; but $R\tilde e_\nu=\psi_\nu\ne0$, its component in $G(\nu)$ being $v_\nu$ (high pairs) or a basis vector of $Q_{\rm low}\cX'$ (Proposition \ref{lem:eig}(ii)). So $\ker R=\{0\}$ and $R$ is invertible. For the common resolvent point $z$, $R(z-\widetilde\cS)^{-1}R^{-1}=(z-A_F)^{-1}$ gives $\mathcal D(A_F)=(z-A_F)^{-1}\cX'=R\,\mathcal D(\widetilde\cS)$, so the intertwining holds on all of $\mathcal D(A_F)$ and $A_F=R\widetilde\cS R^{-1}$; similarity gives $\sigma(A_F)=\sigma(\widetilde\cS)$, and $T=R^{-1}$ has the stated properties.
\end{proof}

\begin{proof}[Proof of Theorem \ref{thm:main}]
Choose $q_1,q_2,P_{\rm low}$ and the low target poles satisfying Condition \ref{cond:design}(iii) and Proposition \ref{prop:F}(iii); $\kappa_1,\dots,\kappa_4$ by Definition \ref{def:P} and Proposition \ref{prop:low}; $F_{\mathrm{NS}},F_{\mathrm{CH}}$ by Definition \ref{def:psi}. By Proposition \ref{prop:inv}, $A_F=R\widetilde\cS R^{-1}$, so $A_F$ generates the analytic semigroup $Re^{\widetilde\cS t}R^{-1}$ on $\cX'$ with $\|e^{A_Ft}\|\le\|R\|\|R^{-1}\|M_{\rm tar}e^{-\omega t}$ by Lemma \ref{lem:tar}; \eqref{eq:decay} follows from $\|u\|^2+\|V\|^2=\|V\|_k^2/(4\pi^2k^2)$. $T=R^{-1}$ has the stated properties, and $T\Xi-I=(T-\Xi^{-1})\Xi$ is Hilbert--Schmidt on $\cX$ by Proposition \ref{prop:inv}. Conjugating by the isometry $\operatorname{diag}(\mathcal E_k,I):\cX\to L^2\times L^2$ gives a Hilbert--Schmidt operator on $L^2\times L^2$, an integral operator with a kernel matrix in $L^2((0,1)^2)$; applied to $\operatorname{diag}(\mathcal E_k,I)\Xi^{-1}(V,\phi)=(\mathcal E_k\widehat V,\phi)$ it gives \eqref{eq:transf}.
\end{proof}

\subsection{Computation of the gains}\label{sec:table}

Table \ref{tab:pipeline} is the design: the nine steps that compute the objects in \eqref{eq:gstatic}--\eqref{eq:gfred}, per wavenumber $k$ in the band. Steps 1, 2 and 5 are eigenproblems for ordinary differential operators on $[0,1]$, the rest is linear algebra; nothing is computed online. The last column gives, for each step, the definition of Section \ref{sec:main} it carries out and the result of this section that establishes what the step assumes.

\begin{table}[p]
\centering
\footnotesize
\renewcommand{\arraystretch}{1.05}
\begin{tabular}{@{}p{0.35cm}>{\raggedright\arraybackslash}p{5.6cm}>{\raggedright\arraybackslash}p{6.0cm}>{\raggedright\arraybackslash}p{2.4cm}@{}}
\toprule
& Compute & How & Definition; proof \\
\midrule
1 & reference spectra: Stokes eigenpairs $(e_n,\lambda_n)$ of $S_k$; eigenpairs $(\varphi^0_m,\delta^0_m)$ of the reference phase operator $C^0_k$ on $\mathcal D_\phi$ and the biorthogonal family $\tilde\varphi^0_m$ & two ODE eigenproblems in $y$, of fourth order, with the clamped and the no-flux conditions & Section \ref{sec:plant}; Lemma \ref{lem:C0} \\
2 & low block of the plant: eigenvalues of $\cA$, the plant \eqref{eq:pV}--\eqref{eq:pphi} with all four inputs zero, in the disc $|z|\le N_0$; root vectors $(Z_i,\Phi_i)$ of $\cA$ and $(\tilde Z_i,\tilde\Phi_i)$ of $\cA^*$; $d$ their number; $P$ the spectral projection & an eighth-order ODE eigenproblem in $y$ and its adjoint; $N_0$ as in Condition \ref{cond:design}(ii) & Definition \ref{def:P}; Proposition \ref{prop:loc} \\
3 & Heymann gain $K_L\in\mathbb C^{4\times d}$ & $A_L$: $d\times d$ matrix of $\cA$ on the root vectors; $B_L$: $d\times4$ matrix of $\beta,\omega_2,\alpha,\omega_1$ on the adjoint root vectors; choose $d$ distinct poles $\mu_1,\dots,\mu_d$ in the disc, off $\sigma(\cA)$, and $c_b\in\mathbb C^2$; Heymann's lemma and single-input pole placement give $K_L$ with $\sigma(A_L+B_LK_L)=\{\mu_j\}$ & Definition \ref{def:P}; Proposition \ref{prop:low} \\
4 & pre-feedback gains $g_j,h_j$, $j=1,\dots,4$ & \eqref{eq:gstatic} from steps 2--3 & \\
5 & spectrum of the pre-compensated plant $\cA'$: the plant with the wall conditions \eqref{grp:static} at $F_{\mathrm{NS}}=F_{\mathrm{CH}}=0$; eigenvalues clustered into pairs $G_m=\{\lambda_{n(m)},\delta^0_m\}$, $n(m)$ the index of the Stokes eigenvalue nearest to $\delta^0_m$, singletons $\{\lambda_n\}$, and the low block in the disc; spectral projections $Q_G$; pair bases $v_\nu$ (projections by $Q_{G_m}$ of $e_{n(m)}$ and $\varphi^0_m$) and duals $\tilde v_\nu$; blocks $M_m=\cA'|_{Q_{G_m}\cX'}$ and $\mathbb B_m$, the $2\times2$ matrix of $(\alpha,\omega_1)$ on the pair & the eigenproblem of step 2 with the pre-feedback in the wall conditions; pairs for $m\ge m_2$, $m_2$ as in Condition \ref{cond:design}(ii) & Definitions \ref{def:P}, \ref{def:groups}, Condition \ref{cond:design}(ii); Propositions \ref{prop:loc}, \ref{prop:Bm} \\
6 & shifts $q_1,q_2$, the low phase shifts $p_m$ of \eqref{eq:Plow}, and target poles: $\nu_n=\lambda_n-q_1$, $\nu'_m=\delta^0_m-q_2$, and $d$ low poles $\nu_1,\dots,\nu_d$ & $q_1,q_2$ at least $\omega$ above the leading reference eigenvalues and off a countable union of lines; low poles distinct with real parts $\le-\omega$ and $\det\Sigma\ne0$, $\Sigma$ of \eqref{eq:Sigma} & Definition \ref{def:groups}, Condition \ref{cond:design}(iii); Proposition \ref{prop:F}(iii) \\
7 & $c_\nu\in\mathbb C^2$ for every target pole & pairs: $c_\nu=\mathbb B_m^{-1}(\nu-M_m)v_\nu$; singletons: $c_{\nu_n}=\big((\nu_n-\mu'_n)/\alpha'_n\big)(1,0)^T$; low poles: $c_{\nu_j}=(\nu_j-\mu_j)c_b$ & Definition \ref{def:psi} \\
8 & $f=(f_\nu)$ & solve $(I+\mathcal C)f=c$, $\mathcal C$ the matrix \eqref{eq:coef} built from the resolvents of the blocks of step 5, truncated at $n_*$; the high block is a contraction & Definition \ref{def:psi}; Proposition \ref{prop:F} \\
9 & Fredholm gains $g^{\rm F}_3,h^{\rm F}_3,g^{\rm F}_4,h^{\rm F}_4$ & \eqref{eq:gfred} from steps 5 and 8 & \\
\bottomrule
\end{tabular}
\caption{Computation of the eight gain functions of \eqref{eq:controller} at a wavenumber $k$ of the band. Steps 1, 2 and 5 are eigenproblems for ordinary differential operators on $[0,1]$; steps 3, 7 and 8 are linear algebra; \eqref{eq:controller} is then evaluated by four quadratures per wavenumber.}
\label{tab:pipeline}
\end{table}

\section{Closed loop in physical variables: proofs of Theorems \ref{thm:exist} and \ref{thm:phys1}}\label{sec:phys}

The design parameters can be taken common to the band: the thresholds $m_2,m_3,n_*$ and the contour $\Gamma_{\rm low}$ are finitely many finite quantities, and the excluded sets of Condition \ref{cond:design}(i) and (iii), and of Proposition \ref{prop:F}(iii) are, for each $k$, of measure zero with empty interior, so their union over $\mathcal B$ is too; the shifts are chosen with $q_1(k)-\lambda_1(k)\ge\omega$ and $q_2(k)-\max\sigma(C^0_k)\ge\omega$ for every $k\in\mathcal B\setminus\{0\}$.

\begin{lemma}[Real inputs for real data]\label{lem:reality}
The design at $-k$ can be taken as the complex conjugate of the design at $k$: $\psi^{(-k)}_\nu=\overline{\psi^{(k)}_\nu}$, $F^{(-k)}[\overline V,\overline\phi]=\overline{F^{(k)}[V,\phi]}$, and likewise for the pre-feedback functionals. For real physical initial data the four wall inputs are real.
\end{lemma}

\begin{lemma}[Mean modes and unactuated modes]\label{lem:sector}
(i) At $k=0$: $V\equiv0$, the coupling vanishes, and the two mean modes are independent. The streamwise mean $u_0$ obeys $u_t=\dfrac1{Re}u_{yy}$, $u(0)=0$, $u(1)=U_c(0,t)$, and is stabilized at any rate $c_0\ge\omega$, for $c_0$ off a countable set, by one scalar Fredholm functional $U_c(0,t)=\int_0^1g_0u\,\dd y$, $g_0\in L^2(0,1)$, with no pre-feedback, with the properties of Theorem \ref{thm:main} restricted to the velocity block: $\{\psi_\nu\}$ a Riesz basis of $L^2(0,1)$, the transformation $I$ minus Hilbert--Schmidt with an $L^2$ kernel, and $\|u_0(t)\|\le C_0e^{-c_0t}\|u_0(0)\|$. The phase mean $\phi_0$ obeys \eqref{grp:phi0}, whose reference operator $C^0_0$ has the eigenvalue $0$, with adjoint eigenvector $1$ (conserved mass: $\int_0^1C^0_0\phi\,\dd y=0$ under no-flux conditions); the phase mean is stabilized at any rate $\omega$ by pre-feedback through $\Theta_c$ and $J_c$ and one scalar Fredholm functional $F_0$ injected through a fixed combination, $(\Theta_c,J_c)^T=K_{\rm s}\phi+c_bF_0[\phi]$ with $c_b\in\mathbb C^2$, $c_b^1\ne0$, with the properties of Theorem \ref{thm:main} restricted to the phase block: $\{\psi_\nu\}$ a Riesz basis of $L^2(0,1)$, the transformation $I$ minus Hilbert--Schmidt with an $L^2$ kernel, and $\|\phi_0(t)\|\le C_0e^{-\omega t}\|\phi_0(0)\|$.

(ii) Let $\bar k$ satisfy Condition \ref{cond:band}. For $|k|\ge\bar k$, in the norm $N_k(V,\phi)^2\coloneqq\|V\|_k^2/(4\pi^2k^2)+\|\phi\|^2$, equivalent to $\|u\|^2+\|V\|^2+\|\phi\|^2$, the uncontrolled block $\cA$ satisfies $\Rea\langle \cA w,w\rangle_{N_k}\le-\omega N_k(w)^2$ and $|\Ima\langle \cA w,w\rangle_{N_k}|\le3\,|\Rea\langle \cA w,w\rangle_{N_k}|$ for $w\in\mathcal D(\cA)$; the direct sum $\mathcal A_\infty$ of the unactuated blocks generates an analytic semigroup on the $\ell^2$ sum of the modal spaces with $\|e^{t\mathcal A_\infty}\|\le e^{-\omega t}$, per mode $\|e^{t\cA}\|\le e^{-c_kt}$ with $c_k\ge\omega$ growing like $k^2$, and $\|\cA e^{s\cA}\|\le Ce^{-\omega s/2}/s$ for $s>0$ with $C$ independent of $k$.

(iii) There is $C$, depending on the plant but not on $k$, such that for $|k|\ge\bar k$ and $w=(V,\phi)\in\mathcal D(\cA)$,
\begin{equation}\label{eq:graph2}
\|V\|_{H^3}+\|\phi\|_{H^4}\le C(1+|k|)^{10}\big(\|\cA w\|_{N_k}+\|w\|_{N_k}\big).
\end{equation}
\end{lemma}

\begin{theorem}[Closed-loop linearized Cahn--Hilliard--Navier--Stokes channel]\label{thm:phys}
Under a common-band design:
\begin{enumerate}
\item[(i)] $A_X$ generates an analytic semigroup on $X$, $\|e^{tA_X}\|_X\le C_Xe^{-\omega t}$, $C_X$ the largest of the finitely many block constants, and $e^{tA_X}$ commutes with complex conjugation of the field.
\item[(ii)] For $w_0\in X$ and $t>0$ every mode is classical; with, for $k\ne0$,
\begin{eqnarray}\label{eq:pressure}
2\pi ki\,p(k)&\coloneqq&\dfrac1{Re}\Lap u(k)+8\pi ki\,y(y-1)u(k)+4(2y-1)V(k)\nonumber\\
&&-\,u_t(k)+2\pi ki\,\gamma\hat{\mathcal M}\phi(k),
\end{eqnarray}
and $p(0,\cdot,t)\coloneqq\int_0^y\gamma\big[\hat{\mathcal M}\phi_y(0,\eta,t)+\ph'(\eta)\mu(0,\eta,t)\big]\dd\eta$, the quadruple $(u,V,p,\phi)$ satisfies \eqref{grp:linu} mode by mode with the wall conditions \eqref{grp:bcphys}, the feedback \eqref{grp:static} on $\mathcal B$, the mean-mode feedbacks at $k=0$, zero inputs off the band, and $p(\cdot,t)\in L^2(\Omega_L)$.
\end{enumerate}
\end{theorem}

Theorem \ref{thm:phys1} is Theorem \ref{thm:phys} read in the physical variables, and Theorem \ref{thm:exist} is Theorem \ref{thm:phys1} with the kernels \eqref{eq:synth} and the mean-mode gains $g_0$ and $c_bh_0$, which are real and square integrable, and with the space $X$ of Definition \ref{def:X}, which contains every smooth field with $u_x+V_y=0$, $V(\cdot,0)=0$ and $V(\cdot,1)=V_c$ since such a field has $V_0=0$ and modes in $\cX'(k)$. The physical feedback is the Fourier synthesis over $\mathcal B$ of the modal laws, real by Lemma \ref{lem:reality}; the band grows with $\omega$ like $\sqrt{\omega Re}$ through the third condition in \eqref{eq:K}, and the wavenumbers outside it are left to viscosity and to the fourth-order phase dissipation.

\section{Simulation}\label{sec:sim}

The nonlinear system \eqref{grp:NS} is integrated on the periodic box $\Omega_L$ in vorticity form, with the gains of \eqref{eq:controller} built from the linearization \eqref{grp:pV} about the stratified equilibrium. The solver carries vorticity $\varpi$, phase, and the scaled chemical potential $\nu$,
\begin{subequations}\label{grp:simNS}
\begin{eqnarray}
\varpi_t+\psi_y\varpi_x-\psi_x\varpi_y&=&\dfrac1{Re}\Delta\varpi+C\,(\nu_y\Phi_x-\nu_x\Phi_y),\label{eq:simNS}\\
\Phi_t+\psi_y\Phi_x-\psi_x\Phi_y&=&\dfrac1{Pe}\Delta\nu,\qquad \nu=-\Delta\Phi+\lambda(\Phi^3-\Phi),\label{eq:simCH}
\end{eqnarray}
\end{subequations}
with $\varpi=\Delta\psi$, $(U,V)=(\psi_y,-\psi_x)$, and $Pe$ the P\'eclet number of the phase, which is \eqref{grp:NS} under
\begin{equation}\label{eq:simmap}
\varepsilon=\lambda^{-1/2},\qquad \rho_0=\lambda/Pe,\qquad \gamma=C\lambda,\qquad \mathcal M=\nu/\lambda .
\end{equation}
The parameters are
\begin{equation}\label{eq:simpar}
Re=24000,\qquad \lambda=400\ \ (\varepsilon=\tfrac1{20}),\qquad \rho_0=\tfrac2{15},\qquad
\gamma=\tfrac{3\sqrt2}{2},\qquad L=\tfrac{50}9 .
\end{equation}
The surface tension of the equilibrium profile, $\tfrac{2\sqrt2}3\gamma\varepsilon$, equals $1/10$, and the equilibrium interface sits at $y=3/10$, more than two thirds of the channel from the actuated wall. The discretization uses $256$ Fourier modes in $x$ under the two-thirds rule, $256$ Chebyshev points in $y$, and a convex-splitting time step of $10^{-3}$.

\begin{figure}[t]
\centering
\includegraphics[width=\textwidth]{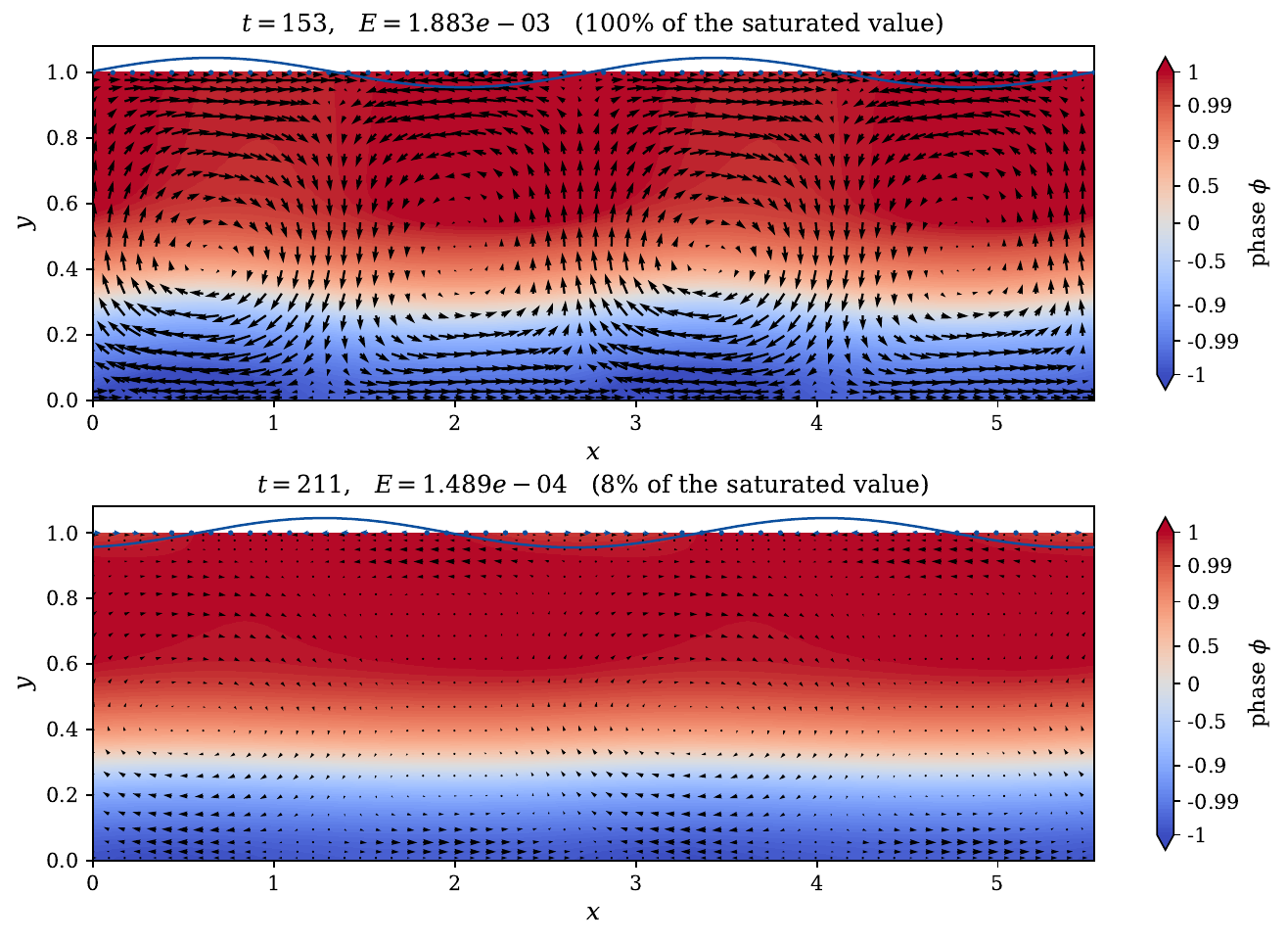}
\caption{Phase field and perturbation velocity at switch-on, $t=153$ (top), and at $t=211$ (bottom), for the parameters \eqref{eq:simpar}. Color is the phase $\phi$ on a scale that resolves the approach to $\pm1$; black arrows are the perturbation velocity; blue arrows and the blue trace at $y=1$ are the commanded wall velocity $(U_c,V_c)$ and the contact angle $\Theta_c$. The waves in the curves of constant $\phi$ and the vortices of the saturated state are both removed.}
\label{fig:simfields}
\end{figure}

\begin{figure}[t]
\centering
\includegraphics[width=0.85\textwidth]{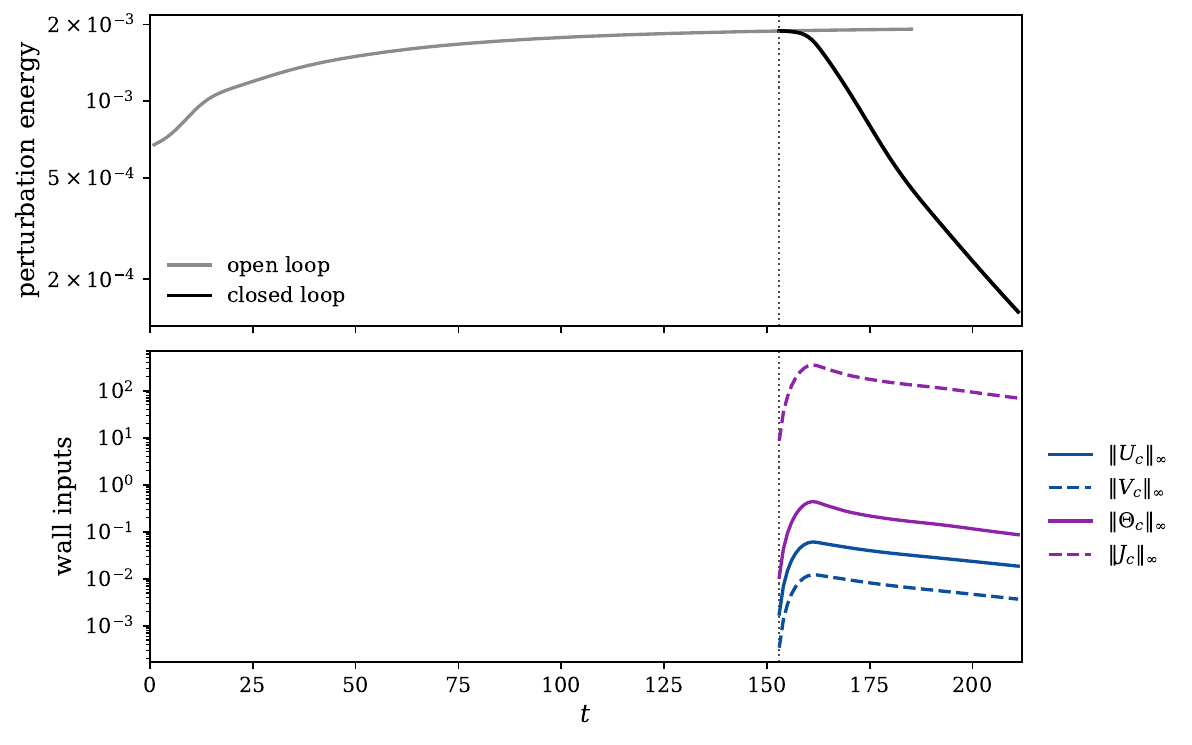}
\caption{Perturbation energy, open loop and closed loop, and the maxima over the wall of the four inputs. The feedback is switched on at $t=153$ (dotted line), from the saturated state.}
\label{fig:simhist}
\end{figure}

\begin{figure}[t]
\centering
\includegraphics[width=\textwidth]{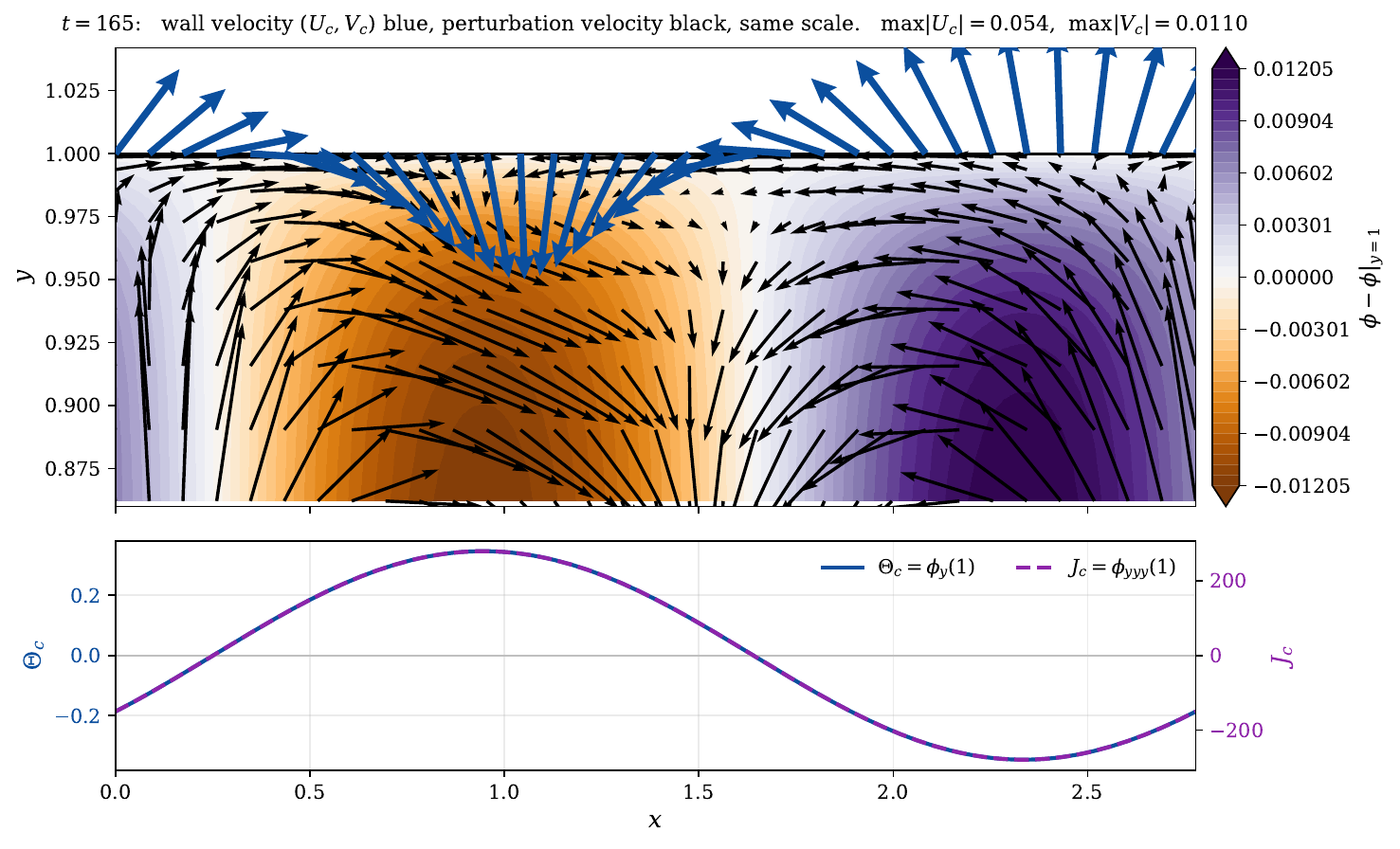}
\caption{One wavelength of the actuated wall at $t=165$. Upper panel: the departure $\phi-\phi|_{y=1}$ of the phase from its wall value, with the perturbation velocity in black and the commanded wall velocity $(U_c,V_c)$ in blue at the wall, both at the same scale. Lower panel: the contact angle $\Theta_c=\phi_y(1)$ (left axis) and the phase-flux input $J_c=\phi_{yyy}(1)$ (right axis) along the same stretch; the two traces nearly coincide because $J_c\approx(4\pi^2k^2+\lambda a(1))\Theta_c$.}
\label{fig:simwall}
\end{figure}

The last term of \eqref{eq:simNS} is the force of the phase on the fluid. In \eqref{eq:NS}--\eqref{eq:NS2} this force is $\gamma\mathcal M\nabla\Phi$, and it acts across the bands of constant $\Phi$ in Figure \ref{fig:simfields}. At the equilibrium the bands are flat, $\mathcal M$ is constant, and the force is balanced by the pressure, like the weight of still water. When the flow bends the bands, $\mathcal M$ is no longer constant along them, the pressure no longer balances the force, and the force stirs the fluid. The stirring bends the bands further. This loop is the instability: in the box chosen here the channel without the phase is stable at every wavenumber $k=m/L$, while the coupled plant is unstable at $m=2$. Condition \ref{cond:band} is a sufficient bound on the band, $\bar k\ge8Re$. Here the band is the set of wavenumbers at which the open-loop plant decays more slowly than the rate assigned on it: $m=1,2$, with leading closed-loop eigenvalues $-0.048$ and $-0.069$ for $q_1=q_2=0.15$, while at $m\ge3$ the leading open-loop eigenvalue is below $-0.06$. The mean modes, stable in open loop, carry no actuation in this run.

The feedback is switched on at $t=153$, after the open-loop energy has leveled off, in a state far outside the range of the linearization from which the gains are computed (Figure \ref{fig:simhist}). In the upper panel of Figure \ref{fig:simfields} the bands are bent into two waves per period, and the velocity is a row of vortices under the waves. In the lower panel, at $t=211$, the bands are flat and the velocity is small. Figure \ref{fig:simwall} shows the four wall inputs.

The simulation confirms the design. The instability exists only because the phase acts on the flow, and the feedback removes it. The gains are computed from the linearization, and they return the nonlinear flow from its saturated state to the equilibrium, with wall velocities of a few percent of the centerline velocity.

\section{Conclusions}

We have achieved arbitrary-rate stabilization of the linearized Cahn--Hilliard--Navier--Stokes channel, for every Reynolds number, immiscibility, mobility, Korteweg coefficient, and stratified equilibrium, by four wall inputs. The essential difficulty is not the stabilization of the two blocks separately, but the coupling of two fourth-order fields whose spectra grow like $n^2$ and $m^4$ and repeatedly approach one another. The $2\times2$ Fredholm design absorbs these near-resonances inside velocity--phase pairs, using the tangential velocity and contact angle as the two stabilizing inputs, while the normal velocity and phase flux carry only the finite-rank pre-feedback. No spectral separation, multiplicity, or nonresonance hypothesis is imposed on the plant. The four-input architecture is not merely sufficient: neither phase input can be omitted, and neither velocity input can be omitted wherever the Orr--Sommerfeld operator has a geometrically double eigenvalue.

The result goes beyond the finite-dimensional boundary stabilization previously available for this system. Relative to \cite{Munteanu21}, the decay rate is assigned rather than inherited from the uncontrolled tail, and the exact linearization about an arbitrary stratified equilibrium is retained. No multiplicity hypothesis is imposed on the unstable spectrum, and the phase field is actuated directly at the wall. The controller is constructive: its gains are obtained from the spectral data by the finite sequence of eigenproblems and linear-algebraic operations in Table~\ref{tab:pipeline}. The two-input Fredholm transformation also requires a different invertibility argument from the scalar constructions of \cite{NSF26,Yih26}. The feedback coefficients are obtained from an infinite system with a contractive tail and finite Schur complement, and invertibility follows from the Fredholm index of the transformation rather than from a completeness theorem for the closed-loop eigenvectors.

The nonlinear simulation provides a test beyond the linear theorem. At $Re=24000$ and $\lambda=400$, the single-phase channel is stable while coupling to the phase field destabilizes the two-phase flow. Gains computed solely from the linearization return the fully nonlinear flow from its saturated state to the stratified equilibrium, with wall velocities of only a few percent of the centerline velocity. Thus the mechanism addressed by the theory---instability created by the interaction of the two fields---is also the mechanism suppressed by the implemented feedback.

\appendix
\section{Proofs of supporting results}
\setcounter{equation}{0}\renewcommand{\theequation}{A.\arabic{equation}}

The proofs are in the order of the statements.

\begin{proof}[Proof of Lemma \ref{lem:ptrace}]
Two integrations by parts on $\Lap$, two on $\cM$; terms at $y=0$ vanish by the clamps and $a'(0)=0$; at $y=1$, $a'(1)=0$ (since $a'=6\ph\ph'$) gives $\mu_y(1)=-\varepsilon^2\phi_{yyy}(1)+(4\pi^2k^2\varepsilon^2+a(1))\phi_y(1)$, and $(\Lap\psi)(1)=\psi_{yy}(1)-4\pi^2k^2\psi(1)$.
\end{proof}

\begin{proof}[Proof of Lemma \ref{lem:orders}]
Boundedness of $B_k$ is Lemma \ref{lem:ns}(iii); the multiplications are bounded since $\ph',y(y-1)\in C^\infty$. For $\phi\in H^1$, $\cM\phi\in H^{-1}$, $\ph'\cM\phi\in H^{-1}$, and $\Lap^{-1}:H^{-1}\to H^1_0$ is an isometry. $\Lap(a\phi)$ is second order against fourth. For \eqref{eq:katobound}: $\|(z-\cS)^{-1}\|\le C/d$ by self-adjointness of $S_k$ and the Riesz basis of $C^0_k$ (Lemma \ref{lem:C0}), and $\|(z-C^0_k)^{-1}\|_{L^2\to H^1}\le C\sup_m m/|z-\delta^0_m|$.
\end{proof}

\begin{proof}[Proof of Lemma \ref{lem:C0}]
(i) Direct verification; $\varphi_{m,y}$ and $\varphi_{m,yyy}$ vanish at both walls; \eqref{eq:bW} from \eqref{eq:omega} with $\varphi_m(1)=\sqrt2(-1)^m$, $\varphi_{m,yy}(1)=-\sqrt2m^2\pi^2(-1)^m$.

(ii) Self-adjointness: $\ipL{C^0_k\phi}{\psi}_{-1}=-\rho_0\ipL{\cM\phi}{\psi}$, symmetric. Write $C^0_k=D_k+V_k$, $V_k\phi\coloneqq\rho_0\Lap(a\phi)$, and $(C^0_k)^*=D_k+V_k^*$, $V_k^*\psi=\rho_0a\Lap\psi$, both on $\mathcal D_\phi$. Kato on circles of radius half the gap about $\delta_m$: the relative bound is $\sup_j m^2/|z-\delta_j|\asymp1/m$; the first-order shift is $\ipL{V_k\varphi_m}{\varphi_m}=-\rho_0(m^2\pi^2+4\pi^2k^2)\ipL{a\varphi_m}{\varphi_m}$ with $\ipL{a\varphi_m}{\varphi_m}=\bar a+O(1/m)$; $\sum\|Q_m-Q^0_m\|^2\le C\sum m^{-2}$; Bari--Markus; completeness by Keldysh from $D_k$; the same for the adjoint, whose eigenvectors are the biorthogonal family.

Traces. Expand $\varphi^0_m=\sum_jc_{mj}\varphi_j$; the series converges in $H^4$, since $\varphi^0_m\in\mathcal D(D_k)$, so it may be differentiated termwise up to order three and evaluated at $y=1$. Projecting $D_k\varphi^0_m=\delta^0_m\varphi^0_m-V_k\varphi^0_m$ on $\varphi_j$ and using self-adjointness of $D_k$,
\begin{equation}\label{eq:cmj}
c_{mj}\,(\delta^0_m-\delta_j)=\ipL{V_k\varphi^0_m}{\varphi_j}=-\rho_0\big(j^2\pi^2+4\pi^2k^2\big)\,\hat f_j,\qquad \hat f_j\coloneqq\ipL{a\varphi^0_m}{\varphi_j},
\end{equation}
the boundary terms in $\ipL{\Lap(a\varphi^0_m)}{\varphi_j}=\ipL{a\varphi^0_m}{\Lap\varphi_j}$ vanishing because $(a\varphi^0_m)_y=a'\varphi^0_m+a\varphi^0_{m,y}=0$ and $\varphi_{j,y}=0$ at both walls. Here $\hat f_j$ are the cosine coefficients of $f\coloneqq a\varphi^0_m$, and $\|f\|_{H^1}\le C\|\varphi^0_m\|_{H^1}\le Cm$ by interpolation between $\|\varphi^0_m\|=1$ and $\|\varphi^0_m\|_{H^4}\le C(|\delta^0_m|+1)$; hence
\begin{equation}\label{eq:l1}
\sum_j|\hat f_j|\le\Big(\sum_jj^2|\hat f_j|^2\Big)^{1/2}\Big(\sum_jj^{-2}\Big)^{1/2}\le C\|f\|_{H^1}\le Cm,\qquad \Big(\sum_j|\hat f_j|^2\Big)^{1/2}\le C .
\end{equation}
For $j\ne m$ and $m\ge m_1$, $|\delta^0_m-\delta_j|\ge c|m^4-j^4|$ by \eqref{eq:d0}. Split $j\ne m$ into $j\ge2m$, where $|m^4-j^4|\ge\dfrac{15}{16}j^4$ and $j^2|c_{mj}|\le C|\hat f_j|$; $j\le m/2$, where $|m^4-j^4|\ge\dfrac{15}{16}m^4$ and $j^2|c_{mj}|\le Cj^4|\hat f_j|/m^4\le C|\hat f_j|$; and $m/2<j<2m$, where $|m^4-j^4|\ge cm^3|m-j|$ and $j^2|c_{mj}|\le Cm|\hat f_j|/|m-j|$. Summing with \eqref{eq:l1} and Cauchy--Schwarz in the middle range,
\begin{equation}\label{eq:sumc}
\sum_{j\ne m}j^2|c_{mj}|\le Cm,\qquad \sum_{j\ne m}|c_{mj}|\le\dfrac Cm ,
\end{equation}
the second by $|c_{mj}|\le4j^2|c_{mj}|/m^2$ for $j\ge m/2$ and $|c_{mj}|\le C|\hat f_j|/m^2$ for $j<m/2$. With $c_{mm}=\big(1-\sum_{j\ne m}|c_{mj}|^2\big)^{1/2}=1+O(1/m^2)$,
\begin{subequations}\label{grp:trres}
\begin{eqnarray}
\varphi^0_m(1)&=&\sqrt2(-1)^mc_{mm}+\sum_{j\ne m}c_{mj}\sqrt2(-1)^j,\label{eq:trres}\\
\varphi^0_{m,yy}(1)&=&-\sqrt2\pi^2\Big(m^2(-1)^mc_{mm}+\sum_{j\ne m}c_{mj}j^2(-1)^j\Big),\label{eq:trres2}
\end{eqnarray}
\end{subequations}
and \eqref{eq:sumc} gives \eqref{eq:ptr} for $\varphi^0_m$. For $\tilde\varphi^0_m=\sum_j\tilde c_{mj}\varphi_j$ the same projection gives $\tilde c_{mj}(\delta^0_m-\delta_j)=\rho_0\ipL{\tilde\varphi^0_m}{\Lap(a\varphi_j)}$, the boundary terms vanishing likewise, and $\Lap(a\varphi_j)=-(j^2\pi^2+4\pi^2k^2)a\varphi_j+2a'\varphi_{j,y}+a''\varphi_j$, so $|\tilde c_{mj}||\delta^0_m-\delta_j|\le C\big(j^2|\hat g_j|+j|\hat h_j|+|\hat k_j|\big)$ with $\hat g_j,\hat k_j$ the cosine coefficients of $a\tilde\varphi^0_m$, $a''\tilde\varphi^0_m$ and $\hat h_j$ the sine coefficients of $a'\tilde\varphi^0_m$, all satisfying \eqref{eq:l1}; the same splitting gives \eqref{eq:sumc} for $\tilde c_{mj}$ and hence \eqref{eq:ptr} for the $L^2$-normalized adjoint eigenvector, and the biorthogonal normalization multiplies it by $\big(\sum_jc_{mj}\tilde c_{mj}\big)^{-1}=1+O(1/m^2)$.
\end{proof}

\begin{proof}[Proof of Proposition \ref{prop:joint}]
$\#\{n:|\lambda_n|\le N\}=\sqrt{ReN}/\pi+O(1)$, $\#\{m:|\delta^0_m|\le N\}=(N/\rho_0\varepsilon^2)^{1/4}/\pi+O(1)$; evaluate at $N=|\lambda_n|$ and $N=|\delta^0_m|$. Then \eqref{eq:bW}, \eqref{eq:ptr}, and Lemma \ref{lem:ns}(i),(iii).
\end{proof}

\begin{proof}[Proof of Proposition \ref{prop:loc}]
The velocity gap at $n\asymp\pi\varepsilon\sqrt{\rho_0Re}\,m^2$ is $\asymp m^2/Re$; the phase gaps are $\asymp m^3$. The contours are chosen as follows. $\Gamma_{G_m}$ is the circle about the midpoint of $G_m$ whose radius reaches halfway to the neighboring velocity eigenvalues. $\Gamma_{\{\lambda_n\}}$ is the circle of radius half the velocity gap. $\Gamma_{G_{\rm low}}$ is a fixed circle. (i) On $\Gamma_{G_m}$ the distance to every exterior velocity eigenvalue and to $\delta^0_m$ is at least $m^2/(2Re)$, and the distance to $\delta^0_{m\pm1}$ is $\gtrsim m^3$. By \eqref{eq:katobound}, $\|\cB'(z-\cS)^{-1}\|\le CRe/m^2+CRe/m\to0$ there, the finite-rank terms contributing $O(Re/m^2)$. On $\Gamma_{\{\lambda_n\}}$, at $\ell\ge1$ gaps from $\delta^0_m$, the distance to the velocity family is $\asymp m^2/Re$ and the distance to $\delta^0_m$ is at least $\ell m^2/(2Re)$, so the bound is $CRe/m^2+CRe/(\ell m)$. The multiplicities inside the contours follow by Kato's perturbation theorem. (ii) The projection difference is $Q_G-Q^0_G=\dfrac1{2\pi i}\oint_{\Gamma_G}(z-\cS)^{-1}\cB'(z-\cA')^{-1}\dd z$, and $|\Gamma_G|\sup\|(z-\cS)^{-1}\|\le C$; the bound of (i) then gives \eqref{eq:BM}. For the summability: between $\delta^0_m$ and $\delta^0_{m+1}$ there are $\asymp Re\,m$ singletons, whose contributions sum to $\sum_\ell(Re/(\ell m))^2\le CRe^2/m^2$, summable in $m$; the $Re/n$ terms sum by $\sum n^{-2}$; the pairs sum by $\sum_mRe^2/m^2$. (iii) Completeness is Keldysh's theorem. After transport by $\Xi$, $(\cA'-z_0)^{-1}=(I+R_0)(\cSo-z_0)^{-1}(I+S_0)$, where $R_0$ is of finite rank (the boundary feedbacks) and $S_0$ is compact (immiscibility, advection and coupling are relatively compact against $\cSo$). The operator $(\cSo-z_0)^{-1}$ is self-adjoint and injective with singular values $\asymp n^{-2}$ and $m^{-4}$, hence in $\mathfrak S_p$ for $p\in(1/2,1)$. Passing to the adjoint places the finite-rank factor on the right, and Keldysh's theorem \cite[Chapter V, Theorem 8.1]{GK69} applies. (iv) This is Lemma \ref{lem:BM}, whose hypothesis $\sum_GQ_G=I$ is (iii) together with (i).
\end{proof}

\begin{proof}[Proof of Lemma \ref{lem:tar}]
The velocity eigenvectors $e_n$ are orthonormal in $\Hk$. The phase eigenvectors of $C^0_k-q_2$ form the Riesz basis of $L^2$ of Lemma \ref{lem:C0}; $P_{\rm low}$ acts on the finite-dimensional span of finitely many of them and is chosen so that the low spectrum of $C^0_k-q_2+P_{\rm low}$ is simple, so the low eigenvectors are replaced by another basis of the same finite-dimensional subspace and the whole family remains a Riesz basis, with a constant $M_{\rm tar}$. $\Xi$ is boundedly invertible (Lemma \ref{lem:real}(ii)). The semigroup is diagonal in this basis with eigenvalues of real part $\le-\omega$ by Condition \ref{cond:design}(iii), and the spectrum lies in a sector since all but finitely many eigenvalues are real and negative.
\end{proof}

\begin{proof}[Proof of Proposition \ref{prop:loc}(v)]
The velocity gap at $n\asymp m^2$ exceeds $2(q_1+q_2+1)$ for $m\ge m_3$; a phase plant eigenvalue within $q_1+q_2+1$ of $\lambda_n-q_1$ is within $2(q_1+q_2+1)$ of $\lambda_n$, hence nearer to $\lambda_n$ than to any other velocity eigenvalue. Symmetrically for $\delta^0_m-q_2$.
\end{proof}

\begin{lemma}[Pre-feedback is invisible at high frequency]\label{lem:static}
Let $\Psi^{\rm b}_{\rm all}(z)\coloneqq(z-\cA)^{-1}B_{\rm all}$ for $z\in\rho(\cA)$. Then $K_{\rm s}\Psi^{\rm b}_{\rm all}(z)$ and $K_{\rm s}(z-\cA)^{-1}$ have norm $\le C/\dist(z,\sigma(\cA)\cap\operatorname{int}\Gamma_{\rm low})$, and for $z\in\rho(\cA)$ with $\det(I-K_{\rm s}\Psi^{\rm b}_{\rm all}(z))\ne0$,
\begin{equation}\label{eq:static4}
(z-\cA')^{-1}\BF=\Psi^{\rm b}(z)+\Psi^{\rm b}_{\rm all}(z)\big(I-K_{\rm s}\Psi^{\rm b}_{\rm all}(z)\big)^{-1}K_{\rm s}\Psi^{\rm b}(z),\qquad \Psi^{\rm b}\coloneqq(z-\cA)^{-1}\BF .
\end{equation}
In particular, on $\Gamma_{G_m}$, $\|K_{\rm s}\Psi^{\rm b}_{\rm all}(z)\|+\|K_{\rm s}(z-\cA)^{-1}\|\le Cm^{-4}$.
\end{lemma}

\begin{proof}
$K_{\rm s}=K_LP$ with $P=\sum_{i\le d}\chi_i\ipL{\cdot}{\tilde\chi_i}_{\cX}$, $\tilde\chi_i$ root vectors of $\cA^*$ for the eigenvalues $\bar\mu^0_i$ inside $\overline{\Gamma_{\rm low}}$. For a column $\Psi^{\rm b}_B(z)$ of $\Psi^{\rm b}_{\rm all}$ and an adjoint eigenvector $\tilde\chi$: $\Psi^{\rm b}_B$ solves $(z-\mathcal A_{k,\max})\Psi^{\rm b}_B=0$ with unit trace in the slot of $B$ and zero in the others, so the trace identities \eqref{eq:vtrace}, \eqref{eq:ptrace} give $\ipL{\mathcal A_{k,\max}\Psi^{\rm b}_B}{\tilde\chi}=\ipL{\Psi^{\rm b}_B}{\cA^*\tilde\chi}+\beta_B[\tilde\chi]$, with $\beta_B\in\{\alpha,\beta,\omega_1,\omega_2\}$ the wall functional of $B$; hence $(z-\mu^0)\ipL{\Psi^{\rm b}_B}{\tilde\chi}=\beta_B[\tilde\chi]$. For a Jordan chain the same computation gives a finite recursion with the same bound. So $|\ipL{\Psi^{\rm b}_B(z)}{\tilde\chi_i}|\le C/\dist(z,\mu^0_i)$. Likewise $\ipL{(z-\cA)^{-1}x}{\tilde\chi_i}=\ipL{x}{(\bar z-\cA^*)^{-1}\tilde\chi_i}$ and $(\bar z-\cA^*)^{-1}$ acts on the finite chain of $\tilde\chi_i$ with norm $\le C/\dist(z,\mu^0_i)$. Formula \eqref{eq:static4}: the response $x$ of $\cA'$ to the exogenous trace $c$ is the response of $\cA$ to the trace $K_{\rm s}x+c$, i.e.\ $x=\Psi^{\rm b}_{\rm all}(K_{\rm s}x+c)$, solved by $x=\Psi^{\rm b}_{\rm all}c+\Psi^{\rm b}_{\rm all}(I-K_{\rm s}\Psi^{\rm b}_{\rm all})^{-1}K_{\rm s}\Psi^{\rm b}_{\rm all}c$. On $\Gamma_{G_m}$, $\dist(z,\operatorname{int}\Gamma_{\rm low})\asymp m^4$.
\end{proof}

Lemma \ref{lem:static} also supplies the finite-rank absorption in Proposition \ref{prop:loc}: the pre-feedback changes the resolvent on the high contours by $\Psi^{\rm b}_{\rm all}(I-K_{\rm s}\Psi^{\rm b}_{\rm all})^{-1}K_{\rm s}(z-\cA)^{-1}=O(m^{-4})$ in norm, since $\|\Psi^{\rm b}_{\rm all}(z)\|=O(1)$ there by \eqref{eq:PsiU}--\eqref{eq:PsiW} below.

\begin{proof}[Proof of Proposition \ref{prop:Bm}]
Reference responses. $\Psi^0_U(z)\coloneqq(z-S_k)^{-1}B_{U_c}$ and $\Psi^0_\Theta(z)\coloneqq(z-C^0_k)^{-1}B_{\Theta_c}$, the states of the reference blocks with unit tangential and unit contact-angle trace at frequency $z$, have the expansions
\begin{equation}\label{eq:Psi0}
\Psi^0_U(z)=\sum_\ell\dfrac{\alpha[e_\ell]}{z-\lambda_\ell}\,e_\ell,\qquad
\Psi^0_\Theta(z)=\sum_j\dfrac{\omega_1[\tilde\varphi^0_j]}{z-\delta^0_j}\,\varphi^0_j ,
\end{equation}
the first by \eqref{eq:vtrace} as in \cite[Lemma 13]{NSF26}, the second by pairing $(z-C^0_{k,\max})\Psi^0_\Theta=0$ with $\tilde\varphi^0_j$ through \eqref{eq:ptrace}: $(z-\delta^0_j)\ipL{\Psi^0_\Theta}{\tilde\varphi^0_j}=\omega_1[\tilde\varphi^0_j]$. Consequently $\dfrac1{2\pi i}\oint_{\Gamma_{G_m}}\Psi^0_U\dd z=\alpha[e_{n(m)}]e_{n(m)}$ and $\dfrac1{2\pi i}\oint_{\Gamma_{G_m}}\Psi^0_\Theta\dd z=\omega_1[\tilde\varphi^0_m]\varphi^0_m$. On $\Gamma_{G_m}$, with $|z-\lambda_\ell|\ge c|\ell^2-n^2|/Re$ for $\ell\ne n$, $|z-\lambda_n|\ge cn/Re$, and $|z-\delta^0_j|\ge c|j^4-m^4|$ for $j\ne m$, $|z-\delta^0_m|\ge cm^2/Re$,
\begin{equation}\label{eq:PsiU}
\|\Psi^0_U(z)\|_k^2=\sum_\ell\dfrac{|\alpha[e_\ell]|^2}{|z-\lambda_\ell|^2}\le C,\qquad
\|\Psi^0_\Theta(z)\|^2\le C\sum_j\dfrac{j^4}{|z-\delta^0_j|^2}\le CRe^2 ,
\end{equation}
\begin{equation}\label{eq:PsiW}
\|\Psi^0_\Theta(z)\|^2_{H^1}\le C\sum_{j}\dfrac{j^6}{|z-\delta^0_j|^2}\le C\Big(\dfrac{m^6}{(m^2/Re)^2}+\sum_{j\ne m}\dfrac{j^6}{|j^4-m^4|^2}\Big)\le C\,Re^2m^2 ,
\end{equation}
the $H^1$ bound because $\|\varphi^0_j-\varphi_j\|_{H^1}\le C$ (interpolation between $\|\varphi^0_j-\varphi_j\|\le C/j$ and $\|\varphi^0_j-\varphi_j\|_{H^4}\le Cj^3$, the latter from $D_k(\varphi^0_j-\varphi_j)=\delta^0_j(\varphi^0_j-\varphi_j)+(\delta^0_j-\delta_j)\varphi_j-V_k\varphi^0_j$), so that $\|\sum_jc_j\varphi^0_j\|_{H^1}\le C(\sum_jj^2|c_j|^2)^{1/2}+C\sum_j|c_j|$.

Base responses. Let $\Psi^{\rm b}_U,\Psi^{\rm b}_\Theta$ be the responses of $\cA$. $\Psi^{\rm b}_U-\Psi^0_U$ has all four wall traces zero, hence lies in $\mathcal D(\cA)=\mathcal D(\cS)$, and $(z-\cA)(\Psi^{\rm b}_U-\Psi^0_U)=\cB\Psi^0_U$, where $\cB\Psi^0_U=(B_k\Psi^0_U,\,-\ph'\Psi^0_U)$ is a vector of $\cX$ of norm $\le C\|\Psi^0_U\|_k\le C$: $\Psi^0_U$ is pure velocity with $\Psi^0_U(1)=0$, so the Dirichlet $\Lap^{-1}$ in $B_k$ applies. Likewise $(z-\cA)(\Psi^{\rm b}_\Theta-\Psi^0_\Theta)=\cB\Psi^0_\Theta=\big(-4\pi^2k^2\gamma\Lap^{-1}\ph'\cM\Psi^0_\Theta,\ 8\pi ki\,y(y-1)\Psi^0_\Theta\big)$, of norm $\le C\|\ph'\cM\Psi^0_\Theta\|_{H^{-1}}+C\|\Psi^0_\Theta\|\le C\|\Psi^0_\Theta\|_{H^1}\le CRe\,m$ by \eqref{eq:PsiW}. Since $\|(z-\cA)^{-1}\|\le CRe/m^2$ on $\Gamma_{G_m}$ (Proposition \ref{prop:loc} for $\cA$),
\begin{equation}\label{eq:base}
\|\Psi^{\rm b}_U(z)-\Psi^0_U(z)\|\le\dfrac{CRe}{m^2},\qquad
\|\Psi^{\rm b}_\Theta(z)-\Psi^0_\Theta(z)\|\le\dfrac{CRe^2}{m},\qquad z\in\Gamma_{G_m}.
\end{equation}

Pre-feedback correction. By Lemma \ref{lem:static}, $\|K_{\rm s}\Psi^{\rm b}_{\rm all}(z)\|\le Cm^{-4}$ and $\|\Psi^{\rm b}_{\rm all}(z)\|\le C$ on $\Gamma_{G_m}$ (the $V_c$ and $J_c$ columns by \cite[Lemma 12]{NSF26} and by $\omega_2=O(1)$ with \eqref{eq:PsiU}), so $\|(z-\cA')^{-1}\BF-\Psi^{\rm b}(z)\|\le Cm^{-4}$ there.

Contour integration over $\Gamma_{G_m}$, of length $\asymp m^2/Re$, gives
\begin{equation}\label{eq:QB}
Q_{G_m}B_{U_c}=\alpha[e_{n(m)}]\,e_{n(m)}+r_U,\qquad
Q_{G_m}B_{\Theta_c}=\omega_1[\tilde\varphi^0_m]\,\varphi^0_m+r_\Theta,
\end{equation}
with $\|r_U\|\le C$ and $\|r_\Theta\|\le CRe\,m$.

Basis change. $Q_{G_m}B_{U_c}=Q_{G_m}(Q_{G_m}B_{U_c})=\alpha[e_{n}]Q_{G_m}e_{n}+Q_{G_m}r_U$, and $Q_{G_m}e_n=v_1+Q_{G_m}(e_n-\Xi e_n)$ with $\|e_n-\Xi e_n\|_k\le C|\kappa_1[e_n,0]|\le CRe/n^2$ (the pairing $\kappa_1[e_n,0]=\ip{e_n}{W}$ with $W\in\mathcal D(S_k)$, as in the proof of Lemma \ref{lem:real}(ii), and $S_ke_n=\lambda_ne_n$); $\|Q_{G_m}\|\le C$ uniformly by Proposition \ref{prop:loc}(iv). So $Q_{G_m}B_{U_c}=\alpha[e_n]v_1+O(1)$, and similarly $Q_{G_m}B_{\Theta_c}=\omega_1[\tilde\varphi^0_m]v_2+O(Re\,m)$. Since $\|v_i-\tilde e_i\|\le CRe/m$ for the orthonormal pair $\tilde e_1=e_n$, $\tilde e_2=\varphi^0_m$ (the latter up to the Riesz constant), the coordinates in $\{v_1,v_2\}$ of a vector of norm $r$ are $O(r)$, and \eqref{eq:Bm} follows with $o(1)$ replaced by $O(1/m)$. Finally $\|\mathbb B_m^{-1}\|\le\|(I+E)^{-1}\|\,\|\operatorname{diag}(\alpha[e_n],\omega_1[\tilde\varphi^0_m])^{-1}\|\le C/n(m)$ by \eqref{eq:bjoint}--\eqref{eq:bjoint2}.
\end{proof}

\begin{lemma}[Oscillatory overlap]\label{lem:overlap}
$\big|\ip{\Lap^{-1}\ph'\cM\varphi^0_m}{\Xi e_{n(m)}}\big|=O(1/m)$.
\end{lemma}

\begin{proof}[Proof of Lemma \ref{lem:overlap}]
$\ip{\Lap^{-1}f}{W}=-\ipL f{W}$ for $W\in H^1_0$, so the quantity is $\ipL{\ph'\cM\varphi^0_m}{e_n}$ up to the $O(1/n)$ correction from $\Xi$. Here $\cM\varphi^0_m=\rho_0^{-1}\delta^0_m\Lap^{-1}\varphi^0_m$ (Neumann inverse), of $L^2$ norm $\asymp m^2$ and $H^1$ norm $\asymp m^3$; $e_n$ oscillates at frequency $\sigma_n\asymp n\pi$ with $\|e_n\|_{L^2}\asymp1/n$ and $\|E_n\|_{L^2}\asymp1/n^2$ for its antiderivative $E_n$ vanishing at $y=0$ (Lemma \ref{lem:ns}(i)). One integration by parts, $\ipL{\ph'\cM\varphi^0_m}{e_n}=-\ipL{(\ph'\cM\varphi^0_m)_y}{E_n}+\ph'(1)\cM\varphi^0_m(1)\overline{E_n(1)}$, with $\ph'(1)=0$, gives $O(m^3n^{-2})=O(m^{-1})$.
\end{proof}

\begin{proof}[Proof of Proposition \ref{lem:eig}]
(i) The identity: $(\nu-\cA')\psi_\nu=(\nu-M_m)v_\nu+(I-Q_{G_m})\BF c_\nu=Q_{G_m}\BF c_\nu+(I-Q_{G_m})\BF c_\nu$; the resolvent in \eqref{eq:cnu} exists by Proposition \ref{prop:loc}(v). \eqref{eq:own}: since $Q_{G_m}$ commutes with $\cA'$, $(\nu-M_m)v_\nu=(\nu-\varsigma)v_\nu-Q_{G_m}\cB'\tilde e_\nu$ for $v_\nu=Q_{G_m}\tilde e_\nu$ with $\cS\tilde e_\nu=\varsigma\tilde e_\nu$, and $|\nu-\varsigma|=q_i$. For the phase mode, $\cB'\varphi^0_m$ has phase component $8\pi ki\,y(y-1)\varphi^0_m$, of norm $O(1)$, and velocity component $-4\pi^2k^2\gamma\Lap^{-1}\ph'\cM\varphi^0_m$, of norm $\asymp m$ in $\Hk$; its component in $Q^0_{G_m}\cX$ is $O(1/m)$ by Lemma \ref{lem:overlap}, and $\|(Q_{G_m}-Q^0_{G_m})\cB'\varphi^0_m\|\le O(Re/m)\cdot O(m)=O(Re)$. So $\|(\nu'_m-M_m)v\|\le C(q_2+1)$, and $\|\mathbb B_m^{-1}\|\le C/n$ by Proposition \ref{prop:Bm}. For the velocity mode, $\cB'\Xi e_n$ is $B_k\Xi e_n$ plus the finite-rank pre-feedback terms, of norm $O(1)$, plus $\ph'\Xi e_n$ in $L^2$, of norm $O(1/n)$; so $\|(\nu_n-M_m)v\|\le C(q_1+1)$. \eqref{eq:other}: write $\BF c_\nu$ in the plant's Riesz basis of subspaces; on a velocity singleton $\{\lambda_\ell\}$ its coefficient is $\alpha[e_\ell]c^1_\nu+o(\ell)c^2_\nu$ and $|\nu-\mu'_\ell|\ge c|\ell^2-n^2|/Re$, so the velocity contribution is $\le|c_\nu|^2\sum_{\ell\ne n}C\ell^2Re^2/|\ell^2-n^2|^2\le C_q|c_\nu|^2$; on a pair $G_{m'}$, $m'\ne m$, the coefficient is $\omega_1[\tilde\varphi^0_{m'}]c^2_\nu+o(m'^2)c^1_\nu$ with $|\omega_1|\asymp m'^2$, and by Proposition \ref{prop:loc}(v) $|\nu-\delta^0_{m'}|\ge c\,n/Re$ for the nearest and $\gtrsim|m'^4-m^4|$ beyond, so the phase contribution is $\le|c_\nu|^2\big(Re^2+\sum_{m'}m'^4/|m'^4-m^4|^2\big)$. Then $\|v_\nu-\Xi\tilde e_\nu\|\le\|Q_{G_m}-Q^0_{G_m}\|=O(Re/m)$ and Proposition \ref{prop:loc}(ii).

(ii) $Q_{\rm low}\psi_{\nu_j}=(\nu_j-\mu_j)(\nu_j-\cA'|_{Q_{\rm low}\cX'})^{-1}Q_{\rm low}\BF c_b$; a relation $\sum a_j(\nu_j-A'_L)^{-1}b=0$ with distinct $\nu_j$ gives $p(A'_L)b=0$ with $\deg p<d$, contradicting cyclicity, and the similarity of Proposition \ref{prop:low} transfers this. Analyticity is that of the resolvent. As $\nu_j\to\mu_j$, $(\nu_j-\mu_j)(\nu_j-\cA')^{-1}\BF c_b$ tends to the leading Laurent coefficient at $\mu_j$ applied to $\BF c_b$, nonzero since $b$ is cyclic.
\end{proof}

\begin{proof}[Proof of Lemma \ref{lem:real}]
(i) The wall data are lifted into the equation as in \cite{LT83}. Fix liftings $\ell_1,\dots,\ell_4\in H^4\times H^4$, each with one of the four wall traces $V(1),\phi_{yyy}(1),V_y(1),\phi_y(1)$ at $y=1$ equal to one, in this order, the other three zero, and the clamps at $y=0$. For $x\in\cX$ with wall traces $\tau(x)\in\mathbb C^4$ (defined for $x$ in the maximal domain), $x-\sum_i\tau_i(x)\ell_i\in\mathcal D(\cA)$, and $\mathcal A_{k,-1}x=\cA\big(x-\sum_i\tau_i(x)\ell_i\big)+\sum_i\tau_i(x)\,\mathcal A_{k,-1}\ell_i$; the trace identities \eqref{eq:vtrace}, \eqref{eq:ptrace} give \eqref{eq:Bcol}, with $\mathcal A_{\max}\coloneqq\mathcal A_{k,\max}$. Hence $\mathcal A_{k,-1}x+B_{\rm all}\mathcal Kx=\mathcal A_{\max}x+B_{\rm all}\big(\mathcal Kx-\tau(x)\big)$, and this lies in $\cX$ if and only if $\mathcal A_{\max}x\in\cX$ and $\tau(x)=\mathcal Kx$, because the four columns of $B_{\rm all}$ are independent modulo $\cX$: if $\sum_ia_iB_{\rm all}e_i\in\cX$ then $\mathcal A_{k,-1}\big(\sum_ia_i\ell_i\big)=\sum_ia_iB_{\rm all}e_i+\mathcal A_{\max}\big(\sum_ia_i\ell_i\big)\in\cX$, so $\sum_ia_i\ell_i\in\mathcal D(\cA)$, whose four traces at $y=1$ vanish, while those of $\sum_ia_i\ell_i$ are $(a_1,\dots,a_4)$; hence $a=0$. That is \eqref{eq:real}.

(ii) For $x=(V_0,\phi)\in\cX$ seek $\Xi x=(V_0+rh,\phi)\in\cX'$: the condition $V(1)=\kappa_1[V,\phi]$ reads $r=\kappa_1[V_0,\phi]+r\kappa_1[h,0]$, solved uniquely by $r=\kappa_1[V_0,\phi]/(1-\kappa_1[h,0])$. Given $(V,\phi)\in\cX'$, $(V-V(1)h,\phi)\in\cX$ and $\Xi$ maps it back to $(V,\phi)$ since $\kappa_1[V-V(1)h,\phi]=V(1)-V(1)\kappa_1[h,0]$. Both maps are bounded; $\Xi-I=(h,0)\otimes\kappa_1/(1-\kappa_1[h,0])$ has rank one. Existence of $h$: $\kappa_1[V,0]=\ip VW$ with $W$ the velocity component of $\sum_i\overline{K_{L,1i}}\tilde\chi_i$, an element of $H^2_0$ since the adjoint root vectors of $\cA$ lie in $\mathcal D(\cA^*)$; so $\kappa_1[h,0]=-\ipL{h}{\Lap W}$ for every lifting $h$ (the boundary term vanishes as $W_y(1)=0$). If $\Lap W\ne0$, this takes every complex value as $h$ ranges over the liftings; if $\Lap W=0$ then $W=0$ and $\kappa_1[h,0]=0\ne1$.
\end{proof}

\begin{proof}[Proof of Proposition \ref{prop:low}]
Controllability of $(A_L,B_L)$ is Theorem \ref{thm:four} applied to the spectral block $X_L$. Heymann's lemma gives $K^{(1)}_L$ with $b$ cyclic for $A_L+B_LK^{(1)}_L$; single-input pole placement through $b$ then gives $K^{(2)}_L$, acting through the $U_c,\Theta_c$ rows in the ratio $c_b$, with $\sigma(A_L+B_L(K^{(1)}_L+K^{(2)}_L))=\{\mu_1,\dots,\mu_d\}$, and $b$ remains cyclic since cyclicity is invariant under feedback through $b$. Since $K_{\rm s}=K_LP$ vanishes on $(I-P)\cX$, an element of $(I-P)\cX\cap\mathcal D(\cA)$ satisfies the wall conditions of $\cA'$ and $\cA'x=\cA x$ there; $(I-P)\cX$ is $\cA$-invariant. For the low eigenvectors: by Lemma \ref{lem:real}, $\cA'y=\mathcal A_{k,-1}y+B_{\rm all}K_{\rm s}y$ for $y\in\mathcal D(\cA')$; for $y_j=x_j+\Lambda x_j$ one has $K_{\rm s}y_j=K_Lx_j$ because $P\Lambda x_j=0$, $\mathcal A_{k,-1}x_j=A_Lx_j$, and $\mathcal A_{k,-1}\Lambda x_j=A_{H,-1}\Lambda x_j$; splitting $B_{\rm all}K_Lx_j=P_{-1}B_{\rm all}K_Lx_j+(I-P_{-1})B_{\rm all}K_Lx_j$ and using $A_Lx_j+P_{-1}B_{\rm all}K_Lx_j=A'_Lx_j=\mu_jx_j$ together with $(\mu_j-A_H)_{-1}\Lambda x_j=(I-P_{-1})B_{\rm all}K_Lx_j$ gives $\cA'y_j=\mu_jy_j$; since $\mu_jy_j\in\cX$, Lemma \ref{lem:real} with $\mathcal K=K_{\rm s}$ gives $y_j\in\mathcal D(\cA')$ and $\cA'y_j=\mu_jy_j$; the same lemma is what makes $\cA'$ lower block-triangular in $X_L\oplus(I-P)\cX$ despite its feedback-dependent domain. The $y_j$ are independent, the $\mu_j$ lie inside $\Gamma_{\rm low}$, and $\sigma(\cA')$ has no other points there since $\cA'$ is lower block-triangular in $X_L\oplus(I-P)\cX$ with diagonal blocks $A'_L$ and $A_H$; so $Q_{\rm low}\cX'=\spn\{y_j\}$. The map $x\mapsto x+\Lambda x$ is the similarity, and it carries $b$ to $Q_{\rm low}\BF c_b$.
\end{proof}

\begin{proof}[Proof of Proposition \ref{prop:F}]
(i) By \eqref{eq:other}, $\|\mathcal C\|_{HS}^2\le\sum_\nu\sum_{G'\ne G(\nu)}\|w_{\nu,G'}\|^2\le C(C_q+Re^2)\sum_\nu|c_\nu|^2<\infty$. For the high block, \eqref{eq:own} gives the bound $C(C_q+Re^2)\sum_{n\ge n_*}(q+1)^2/n^2$, which is below one once $n_*$ is large. (ii) This is the Schur complement of the block $I+\mathcal C_{hh}$, invertible by (i). (iii) The excluded set $\sigma(\cA')\cup\{\lambda_n-q_1\}\cup\{\delta^0_m-q_2\}$ is discrete, so its complement in $\mathbb C$ is open and path connected, and the ordered configuration space $\Omega$ of $d$ distinct points in it is open and connected. The entries of $\mathcal C$ and $c$ are analytic in $(\nu_j)\in\Omega$ by Proposition \ref{lem:eig}(ii), and $(I+\mathcal C_{hh})^{-1}$ is analytic as a Neumann series, so $\det\Sigma$ is analytic on $\Omega$. It is not identically zero: when $\nu_j\to\mu_j$ for each $j$, $c_{\nu_j}\to0$ by Proposition \ref{lem:eig}(ii), so the low rows of $\mathcal C$ tend to zero, $\mathcal C_{ll}\to0$ and $\mathcal C_{lh}\to0$, while $\|\mathcal C_{hh}\|<1$ is unaffected; hence $\Sigma\to I$ and $\det\Sigma\ne0$ near such configurations. The zero set of an analytic function that is not identically zero on a connected open set has empty interior, so $\Omega\cap\{\Rea\nu_j<-\omega\}$, which is nonempty and open, contains points with $\det\Sigma\ne0$. (iv) $F$ is bounded by Proposition \ref{prop:loc}(iv), since $(\|f_G\|)\in\ell^2$, and $F\psi_\nu=c_\nu$ is \eqref{eq:coef}.
\end{proof}

\begin{proof}[Proof of Proposition \ref{prop:inv}(i)]
$A_F$ is a rank-two boundary perturbation of $\cA'$ with bounded feedback functional. The resolvent formula is the standard one for such perturbations, and it gives closedness and compactness of the resolvent wherever $\det(I-F\Psi(z))\ne0$. Next, $\|\Psi(z)\|\to0$ as $z\to+\infty$. For the velocity column this is \cite[proof of Theorem 5, Step 3]{NSF26}. For the contact-angle column, let $\ell^{(z)}(y)\coloneqq z^{-1/4}\zeta\big(z^{1/4}(1-y)\big)$ with $\zeta\in C^\infty_c([0,1))$, $\zeta'(0)=-1$, $\zeta(0)=\zeta''(0)=\zeta'''(0)=0$, so that $\ell^{(z)}_y(1)=1$ and the other three traces at $y=1$ vanish. Then $(z-\cA')^{-1}B_{\Theta_c}=\ell^{(z)}-(z-\cA')^{-1}(z-\mathcal A'_{k,\max})\ell^{(z)}$. Here $\|\ell^{(z)}\|=O(z^{-3/8})$, $\|\partial_y^4\ell^{(z)}\|=O(z^{5/8})$, and $\|(z-\cA')^{-1}\|\le C/z$ for large real $z$ by sectoriality, so the norm is $O(z^{-3/8})$; the lower-order and coupling terms are smaller. For such $z$, $\det(I-F\Psi(z))\ne0$ and $z\in\rho(\widetilde\cS)$. Finally, $(\nu-\cA')\psi_\nu=\BF c_\nu$ in $\mathcal X_{k,-1}$ by Proposition \ref{lem:eig} and \eqref{eq:lowpsi}, and $F\psi_\nu=c_\nu$ by Proposition \ref{prop:F}(iv). Hence $\mathcal A_{k,-1}\psi_\nu+B_{\rm all}\mathcal K\psi_\nu=\cA'\psi_\nu+\BF F\psi_\nu=\nu\psi_\nu\in\cX$, and Lemma \ref{lem:real} gives $\psi_\nu\in\mathcal D(A_F)$ with $A_F\psi_\nu=\nu\psi_\nu$.
\end{proof}

\begin{proof}[Proof of Lemma \ref{lem:reality}]
$\Lap$, $\cM$, $a$, $\ph'$ are even in $k$ and real; $\mathcal L_{-k}\overline V=\overline{\mathcal L_kV}$ and the phase advection $8\pi ki\,y(y-1)$ changes sign with $k$; so $\mathcal A_{-k}\overline w=\overline{\mathcal A_{k}w}$, $\sigma(\mathcal A_{-k})=\overline{\sigma(\mathcal A_{k})}$, and the reference spectra are real and even in $k$. Choosing real pre-feedback profiles, real shifts, and the conjugate low target poles at $-k$, every object of Sections \ref{sec:loc}--\ref{sec:fredholm} at $-k$ is the conjugate of the one at $k$: the pairs are the same, $\Gamma_{G}$ are symmetric, $\overline{\Psi^{(k)}(z)}=\Psi^{(-k)}(\bar z)$, and the excluded sets, defined by vanishing of conjugate-symmetric quantities, coincide. A real field has $(V,\phi)(-k)=\overline{(V,\phi)(k)}$, so the modal inputs at $-k$ are the conjugates of those at $k$ and the synthesized inputs are real.
\end{proof}

\begin{proof}[Proof of Lemma \ref{lem:sector}]
(i) At $k=0$, continuity gives $V_y=0$ with $V(0)=0$, so $V\equiv0$; the Korteweg term in \eqref{eq:pV} carries the factor $k^2$ and the transport term $\ph'V$ vanishes, so \eqref{eq:linphi} at $k=0$ is \eqref{eq:phi0} and \eqref{eq:linu} at $k=0$ is the heat equation for $u_0$. The velocity mean is the single-family case of Sections \ref{sec:ref}--\ref{sec:fredholm} with the phase block deleted and $K_{\rm s}=0$: the state space is $L^2(0,1)$, the reference and the plant coincide with $\frac1{Re}\partial_{yy}$ under Dirichlet conditions, with the orthonormal eigenfunctions $\sqrt2\sin n\pi y$, simple eigenvalues $-n^2\pi^2/Re$, gaps $\asymp n/Re$, and input coefficient $-\sqrt2(-1)^nn\pi/Re$ of $U_c$ on the $n$-th adjoint eigenfunction, by one integration by parts; all clusters are singletons, the low block is empty, Proposition \ref{prop:loc} holds with $Q_G=Q^0_G$, Condition \ref{cond:design}(iii) reads $c_0\ge\omega$ and $c_0\notin\{(m^2-n^2)\pi^2/Re\}$, and Definition \ref{def:psi} and Propositions \ref{lem:eig}--\ref{prop:inv} apply with $\mathbb C$ in place of $\mathbb C^2$ and $\Xi=I$, the target being $\frac1{Re}\partial_{yy}-c_0$. The phase mean is the single-family case of Sections \ref{sec:ref}--\ref{sec:fredholm} with the velocity block deleted: the state space is $L^2(0,1)$, the reference is $C^0_0$ with the Riesz basis and traces of Lemma \ref{lem:C0} (at $k=0$, mass conservation gives $(C^0_0)^*1=0$, so $0\in\sigma(C^0_0)$; the primal zero eigenfunction solves $-\varepsilon^2r''+ar=\text{const}$ and is not the constant unless $a''\equiv0$, since $C^0_01=\rho_0a''$; the adjoint eigenvector $1$ has $\omega_2[1]=-\rho_0\varepsilon^2\ne0$, while $\omega_1[1]=\rho_0a(1)$ may vanish; the zero eigenvalue is part of the finite low block); there is one spectral family, all high pairs are singletons with gaps $\asymp m^3$, so Proposition \ref{prop:loc} holds with no pairing; the Fredholm input is $B_0\coloneqq[B_{\Theta_c}\ B_{J_c}]c_b$ for a fixed $c_b\in\mathbb C^2$ with $c_b^1\ne0$, with coefficients $c_b^1\omega_1[\tilde\varphi^0_m]+c_b^2\omega_2[\tilde\varphi^0_m]=c_b^1\omega_1[\tilde\varphi^0_m](1+O(m^{-2}))\asymp m^2$, since $\omega_1[\tilde\varphi^0_m]\asymp m^2$ by \eqref{eq:bjoint2} while $\omega_2[\tilde\varphi^0_m]=O(1)$ by \eqref{eq:bjoint3}, so that for every fixed $c_b$ with $c_b^1\ne0$ the contact-angle column dominates the input coefficient at high modes; the low block is controllable from $[B_{\Theta_c}\ B_{J_c}]$ by the unique-continuation argument of Theorem \ref{thm:four} restricted to the phase block; with pre-feedback through both $\Theta_c$ and $J_c$, Heymann makes $b=PB_0$ cyclic (any nonzero $b\in\operatorname{Ran}P[B_{\Theta_c}\ B_{J_c}]$ can be made cyclic, and $c_b$ with $c_b^1\ne0$ and $b\ne0$ exists since $P[B_{\Theta_c}\ B_{J_c}]$ has rank at least one) and pole placement through $b$ puts the low spectrum inside $\Gamma_{\rm low}$, the eigenvalue $0$ among the moved ones; the low closed-loop vectors are \eqref{eq:lowpsi} with $\BF c_b$ replaced by $B_0$, so the same direction carries the Fredholm signal at all modes and no condition on $a(1)$ enters; Definition \ref{def:psi} with $v_\nu=Q_{\{\delta^0_m\}}\varphi^0_m$ and scalar $c_\nu=(\nu-\mu'_m)/b'_m$, $b'_m$ the coefficient of $B_0$ on the $m$-th mode, gives $|c_\nu|\le C(q+1)/m^2$ and $\sum\|\psi_\nu-\varphi^0_m\|^2<\infty$ by the phase sums in the proof of Proposition \ref{lem:eig}; the coefficient system, the closed-loop realization, and the invertibility of the transformation are Propositions \ref{prop:F}--\ref{prop:inv} with $\mathbb C$ in place of $\mathbb C^2$; $\Xi=I$ since no wall value enters the state space. The target is $C^0_0-q_2+P_{\rm low}$ with $q_2-\max\sigma(C^0_0)\ge\omega$, $\max\sigma(C^0_0)\ge0$.

(ii) For $w=(V,\phi)\in\mathcal D(\cA)$, with $\ip{\Lap^{-1}f}{V}=-\ipL fV$,
\begin{equation}\label{eq:numrange}
\langle \cA w,w\rangle_{N_k}=\dfrac{\ip{A_kV}{V}}{4\pi^2k^2}+\gamma\ipL{\ph'\mu}{V}+\ipL{C_k\phi}{\phi}-\ipL{\ph'V}{\phi}.
\end{equation}
Velocity: for $|k|\ge8Re$, Lemma \ref{lem:ns}(v) gives $\Rea\ip{A_kV}{V}\le-\|\Lap V\|^2/(2Re)$ and, for the imaginary part, $|\Ima\ip{A_kV}{V}|\le\|\Lap V\|^2/(2Re)$; also $\|\Lap V\|^2\ge4\pi^2k^2\|V\|_k^2\ge16\pi^4k^4\|V\|^2$. Phase: the quantity $\ipL{C^0_k\phi}{\phi}=\rho_0\ipL{\cM\phi}{\Lap\phi}=-\rho_0\varepsilon^2\|\Lap\phi\|^2+\rho_0\ipL{a\phi}{\Lap\phi}$ is real, and $\ipL{8\pi ki\,y(y-1)\phi}{\phi}$ is imaginary with modulus $\le2\pi|k|\|\phi\|^2$; with $\|\Lap\phi\|\ge4\pi^2k^2\|\phi\|$, 
\begin{eqnarray}
\Rea\ipL{C_k\phi}{\phi}&\le&-\rho_0\varepsilon^2\|\Lap\phi\|^2+\rho_0\|a\|_\infty\|\phi\|\|\Lap\phi\|\le-\rho_0\Big(\varepsilon^2-\dfrac{\|a\|_\infty}{4\pi^2k^2}\Big)\|\Lap\phi\|^2\nonumber\\
&\le&-\dfrac12\rho_0\varepsilon^2\|\Lap\phi\|^2\label{eq:phasereal}
\end{eqnarray}
by the second condition in \eqref{eq:K}. Coupling: $|\ipL{\ph'\mu}{V}|\le\|\ph'\|_\infty(\varepsilon^2\|\Lap\phi\|+\|a\|_\infty\|\phi\|)\|V\|$ and $|\ipL{\ph'V}{\phi}|\le\|\ph'\|_\infty\|V\|\|\phi\|$; with $\|\phi\|\le\|\Lap\phi\|/(4\pi^2k^2)$ the two coupling terms in \eqref{eq:numrange} are together bounded by $c_k\|\Lap\phi\|\|V\|$, where $c_k\coloneqq\|\ph'\|_\infty\big(\gamma\varepsilon^2+(\gamma\|a\|_\infty+1)/(4\pi^2k^2)\big)$ satisfies $c_k\le c_{\bar k}$. By Young and $\|V\|^2\le\|\Lap V\|^2/(16\pi^4k^4)$,
\begin{equation}\label{eq:young}
c_k\|\Lap\phi\|\|V\|\le\dfrac18\rho_0\varepsilon^2\|\Lap\phi\|^2+\dfrac{2c_{\bar k}^2}{\rho_0\varepsilon^2}\cdot\dfrac{\|\Lap V\|^2}{16\pi^4k^4}\le\dfrac18\rho_0\varepsilon^2\|\Lap\phi\|^2+\dfrac{\|\Lap V\|^2}{16\pi^2k^2Re},
\end{equation}
the last by the second condition in \eqref{eq:K2}. Hence
\begin{equation}\label{eq:realpart}
\Rea\langle\cA w,w\rangle_{N_k}\le-\dfrac{\|\Lap V\|^2}{16\pi^2k^2Re}-\dfrac38\rho_0\varepsilon^2\|\Lap\phi\|^2\le-\dfrac{\pi^2k^2}{Re}\cdot\dfrac{\|V\|_k^2}{4\pi^2k^2}-6\rho_0\varepsilon^2\pi^4k^4\|\phi\|^2\le-\omega N_k(w)^2
\end{equation}
by the third and fourth conditions in \eqref{eq:K}, using $\|\Lap V\|^2\ge4\pi^2k^2\|V\|_k^2$ and $\|\Lap\phi\|\ge4\pi^2k^2\|\phi\|$. For the imaginary part, the velocity term is at most $\|\Lap V\|^2/(8\pi^2k^2Re)$, the coupling terms at most the right side of \eqref{eq:young}, and the advection term $2\pi|k|\|\phi\|^2\le\|\Lap\phi\|^2/(8\pi^3|k|^3)\le\dfrac18\rho_0\varepsilon^2\|\Lap\phi\|^2$ by the first condition in \eqref{eq:K2}; so $|\Ima\langle\cA w,w\rangle_{N_k}|\le\dfrac{3\|\Lap V\|^2}{16\pi^2k^2Re}+\dfrac14\rho_0\varepsilon^2\|\Lap\phi\|^2\le3|\Rea\langle\cA w,w\rangle_{N_k}|$, uniformly in $k$. Sectoriality, the semigroup bounds, and the derivative bound follow as in \cite[Lemma 16]{NSF26}, the resolvent set containing a right half-plane by Lemma \ref{lem:orders}.

(iii) Write $\cA w=(f_1,f_2)$, so $\|f_1\|_k\le2\pi|k|\|\cA w\|_{N_k}$ and $\|f_2\|\le\|\cA w\|_{N_k}$. Phase: $f_2=-\rho_0\varepsilon^2\Lap^2\phi+\rho_0\Lap(a\phi)+8\pi ki\,y(y-1)\phi-\ph'V$, so $\rho_0\varepsilon^2\|\Lap^2\phi\|\le\|f_2\|+C\|\phi\|_{H^2}+C|k|\|\phi\|+C\|V\|$. Under Neumann conditions $\Lap$ is self-adjoint, so $\|\Lap\phi\|^2\le\|\Lap^2\phi\|\|\phi\|$ and $\|\phi\|_{H^2}\le C(\|\Lap\phi\|+k^2\|\phi\|)\le\eta\|\Lap^2\phi\|+C_\eta(1+k^2)\|\phi\|$ for any $\eta>0$; absorbing, $\|\Lap^2\phi\|\le C(\|f_2\|+(1+k^2)\|\phi\|+\|V\|)$, and $\|\phi\|_{H^4}\le C\big(\|\Lap^2\phi\|+k^2\|\Lap\phi\|+k^4\|\phi\|\big)\le C(1+|k|)^4\big(\|f_2\|+\|\phi\|+\|V\|\big)$. Velocity: $A_kV=f_1+4\pi^2k^2\gamma\Lap^{-1}\ph'\cM\phi$, so $\|A_kV\|_k\le\|f_1\|_k+Ck^2\|\cM\phi\|_{H^{-1}}\le\|f_1\|_k+Ck^2\|\phi\|_{H^1}$, and Lemma \ref{lem:ns}(v) gives $\|V\|_{H^3}\le C(1+|k|)^3(\|A_kV\|_k+\|V\|_k)$. Combining, with $\|V\|\le\|V\|_k/(2\pi|k|)\le N_k(w)$ and $\|V\|_k\le2\pi|k|N_k(w)$, gives \eqref{eq:graph2}.
\end{proof}

\begin{proof}[Proof of Theorem \ref{thm:phys}]
(i) The modal subspaces are orthogonal and $A_X$-invariant; the resolvent is the direct sum of the block resolvents, bounded by the maximum of finitely many sectorial bounds (Theorem \ref{thm:main}, $A_F=R\widetilde\cS R^{-1}$; Lemma \ref{lem:sector}(i)) and the uniform bound of Lemma \ref{lem:sector}(ii); so $A_X$ is sectorial. Parseval decouples the wavenumbers and the decay is the maximum over the finitely many controlled blocks and the mean blocks, and $e^{-\omega t}$ off the band; the semigroup commutes with conjugation by Lemma \ref{lem:reality}. (ii) For $t>0$, analyticity gives $w(t)\in\mathcal D(A_X^r)$ for every $r$ and each mode bootstraps through the fourth-order ODEs to any regularity. The streamwise equation holds by the definition \eqref{eq:pressure}; the normal equation follows as in \cite[Theorem 6]{NSF26} by the vorticity identity, \eqref{eq:pV} having been derived from \eqref{eq:linu}--\eqref{eq:linV} by elimination of $p$, with the Korteweg terms contributing $\gamma\ph'\mu_{xx}$ to the vorticity equation and $\gamma\hat{\mathcal M}\phi_x$ to \eqref{eq:pressure}; the phase equation is the block equation. At $k=0$, \eqref{eq:linV} reads $p_y=\gamma\hat{\mathcal M}\phi_y+\gamma\ph'\mu$, which the stated $p(0,\cdot,t)$ satisfies. Pressure summability: for $|k|\ge\bar k$, Lemma \ref{lem:sector}(ii) gives $\|\mathcal A_{k}w_k(t)\|_{N_k}+\|w_k(t)\|_{N_k}\le C_te^{-c_kt/2}\|w_k(0)\|_{N_k}$ with $C_t$ locally bounded in $t>0$; Lemma \ref{lem:sector}(iii) then bounds $\|p(k,\cdot,t)\|\le C_t(1+|k|)^{10}e^{-c_kt/2}\|w_k(0)\|_{N_k}$, summable over $k$ since $c_k\ge ck^2$; the finitely many modes on the band contribute finitely.
\end{proof}

\begin{lemma}[Bari--Markus for subspaces]\label{lem:BM}
Let $\{Q^0_G\}$ be an orthogonal family of projections with $\sum_GQ^0_G=I$ and $\sup_G\dim Q^0_G<\infty$; let $\{Q_G\}$ be pairwise disjoint projections with $\sum_GQ_G=I$ strongly, $\dim Q_G=\dim Q^0_G$, and $\sum_G\|Q_G-Q^0_G\|^2<\infty$. Then there is a bounded invertible $R_1$ with $R_1Q^0_GR_1^{-1}=Q_G$ for all $G$.
\end{lemma}

\begin{proof}
Let $G_0$ be the finite set of clusters with $\|Q_G-Q^0_G\|\ge\dfrac12$. For $G\notin G_0$ set $R_G\coloneqq Q_G|_{Q^0_G\mathcal X}$, injective since $\|Q_G-Q^0_G\|<1$; for $G\in G_0$ let $R_G:Q^0_G\mathcal X\to Q_G\mathcal X$ be any isomorphism. Define $R_1\coloneqq\sum_GR_GQ^0_G$. Then $R_1-I$ is Hilbert--Schmidt plus finite rank, so $R_1$ is Fredholm of index zero; $R_1x=0$ with $x=\sum Q^0_Gx$ gives, applying $Q_{G'}$ and disjointness, $R_{G'}Q^0_{G'}x=0$ for every $G'$, hence $x=0$. So $R_1$ is invertible, and $R_1Q^0_G=Q_GR_1$ by construction.
\end{proof}

\section*{Declaration of generative AI and AI-assisted technologies in the manuscript preparation process}

The authors' problems, ideas, and results were developed with the assistance of Claude and ChatGPT in final theorem formulation, proofs, and drafting throughout the paper, under the authors' correction and complete verification. After using these tools, the authors reviewed and edited the content as needed and take full responsibility for the content of the published article.

\section*{Data availability}

The simulation data are not deposited; the solver, parameters, and discretization are specified in Section \ref{sec:sim}, and the results are reproducible from them.

\section*{Declaration of Interest}
Declarations of interest: none.

\section*{Funding}
This research was supported  by a Fulbright Grant, which allowed the author Ionu\c{t} Munteanu to conduct research at University of California, San Diego during the 2026-2027 academic year.

\end{document}